\documentclass[11pt]{amsart}
\usepackage[letterpaper,margin=1.05in]{geometry}
\usepackage[T1]{fontenc}
\usepackage{lmodern,microtype}
\usepackage{amsmath,amssymb,amscd,mathtools,enumitem,booktabs,array}
\usepackage{xcolor}
\usepackage[colorlinks=true,linkcolor=blue!45!black,citecolor=blue!45!black,urlcolor=blue!45!black,bookmarksnumbered=true,bookmarksdepth=2]{hyperref}
\hypersetup{pdftitle={Spin Dirac operators and Sullivan's conjecture on the smoothability of Lipschitz manifolds},pdfauthor={Yuan Gao}}
\newcommand{\bibdoi}[1]{doi:\href{https://doi.org/#1}{\nolinkurl{#1}}}
\theoremstyle{plain}
\newtheorem{theorem}{Theorem}[section]
\newtheorem{conjecture}[theorem]{Conjecture}
\newtheorem{corollary}[theorem]{Corollary}
\newtheorem{proposition}[theorem]{Proposition}
\newtheorem{lemma}[theorem]{Lemma}
\theoremstyle{definition}
\newtheorem{definition}[theorem]{Definition}
\newtheorem{example}[theorem]{Example}
\theoremstyle{remark}

\numberwithin{equation}{section}
\allowdisplaybreaks[1]
\setlist[enumerate]{leftmargin=*,itemsep=2pt,topsep=5pt}
\setlist[enumerate]{label=\textup{(\roman*)}}
\setlist[enumerate,1]{label=\upshape(\arabic*)}
\title[Spin Dirac operators and Sullivan's conjecture]{Spin Dirac operators and Sullivan's conjecture on the smoothability of Lipschitz manifolds}
\author{Yuan Gao}
\address{Department of Mathematics, Nanjing University, Nanjing, China}
\email{yuangao@nju.edu.cn}
\date{}
\begin{document}
\begin{abstract}
We prove the smoothability conclusion in Sullivan's Dirac-operator conjecture: a closed oriented Lipschitz manifold admits a compatible smoothing if and only if it carries a cotangent structure whose local spin Dirac operators are essentially self-adjoint relative to the boundary near every point.
We show that this condition holds near a point precisely when the cotangent structure has local degree one there.
When the local degree is one everywhere, the given cotangent structure admits arbitrarily close approximations by cotangent structures induced by compatible smoothings.
If the given bundle also carries a global spin structure, then for each sufficiently close approximation of the cotangent structure, the self-adjoint closure of the Dirac operator of the original cotangent structure represents the spin fundamental class of the corresponding smoothing with the transported spin structure.
In even dimensions we obtain the twisted index formula.
\end{abstract}
\maketitle
\tableofcontents
\nocite{atiyah-singer,baaj-julg,bandara-mcintosh-rosen,bandara-saratchandran,baum-higson-schick,chs,chou,chou-cone,evans,federer,heinonen-keith,heinonen-sullivan,hilsum,kaad,lawson-michelsohn,martio-vaisala,sullivan1979,sullivan1995,sullivan1999,teleman,baer-spin-structure,teschl,matveev-troyanov}
\section{Introduction}\label{sec:1}

Outside dimension four, every topological manifold has a Lipschitz structure, unique up to Lipschitz equivalence \cite[Corollary~3, p.~549]{sullivan1979}.
Once a Lipschitz atlas is given, what determines whether it admits a compatible smooth atlas?
A smoothing is compatible with the given Lipschitz structure if its smooth charts and the original Lipschitz charts have locally bi-Lipschitz changes of coordinates.
In 1995 Sullivan proposed a \emph{Dirac package} for Lipschitz manifolds, including local spinor bundles, their Dirac operators, and an index formula when the bundle in the cotangent structure carries a global spin structure \cite[p.~332]{sullivan1995}.
He conjectured that a Lipschitz manifold carrying the full Dirac package admits a smoothing \cite[pp.~332--333]{sullivan1995}.

Sullivan's construction starts with a Lipschitz vector bundle $E$ and a map $\gamma$ that sends local frames of $E$ to nondegenerate coframes of Whitney flat one-forms.
A Lipschitz inner product on $E$ and a spin structure over a coordinate ball give a local spin Dirac operator.
Its initial domain consists of compactly supported Lipschitz spinors.
Essential self-adjointness \emph{relative to the boundary} means that every compactly supported spinor in the domain of the adjoint is a limit of such spinors in the graph norm of the adjoint.
Sullivan formulated the analytic condition on open sets where the cotangent structure admits spin structures: the associated Dirac operators should be essentially self-adjoint relative to the boundary.
Under this condition, he conjectured that the manifold is smoothable with cotangent structure $(E,\gamma)$ \cite[p.~333]{sullivan1995}.
We state the part of the conjecture that asks for a compatible smoothing of the underlying manifold.

\begin{conjecture}[Sullivan]\label{conj:sullivan-smoothability}
Let $M$ be a closed oriented Lipschitz manifold with a cotangent structure $(E,\gamma)$ in Sullivan's sense and a Lipschitz inner product on $E$.
Suppose that every point has a neighborhood on which the associated spin Dirac operator is essentially self-adjoint relative to the boundary.
Then $M$ admits a smooth structure compatible with its Lipschitz atlas.
\end{conjecture}

The purpose of this paper is to prove Conjecture~\ref{conj:sullivan-smoothability}.
Integrating a local coframe along radial segments from a point $p$ gives a map to Euclidean space.
On a sufficiently small ball its differential is invertible almost everywhere, yet the map can branch at $p$.
We show that the local spin Dirac operator is essentially self-adjoint relative to the boundary near $p$ exactly when the radial map has local degree one at $p$.

For cotangent structures in his sense, Sullivan defined the local degree and proved that a structure of degree one everywhere can be approximated by smooth cotangent structures \cite[Theorems~1 and~2]{sullivan1995}.
Heinonen and Sullivan identified the local degree of a Cartan--Whitney presentation with the index of the map obtained by radial integration \cite[Theorems~2.2 and~4.2, and equation~(4.5)]{heinonen-sullivan}.
Heinonen and Keith showed that $W^{1,2}_{\mathrm{loc}}$ regularity of the coframe makes the radial maps local homeomorphisms, so that the smoothing argument applies \cite[Theorems~1.1 and~1.4, Remark~8.2(a) and \S8.3]{heinonen-keith}.

Chou studied Dirac operators initially defined on smooth spinors compactly supported in the regular part of spaces with conical or polyhedral singularities.
Sullivan cited Chou's work on polyhedral branched covers of Euclidean space as evidence that a Dirac operator can detect branching \cite[p.~5 of the author's version]{sullivan1999}.
Theorem~\ref{thm:bld} gives a branching criterion for orientation-preserving maps of bounded length distortion between Euclidean domains, using compactly supported Lipschitz spinors on the whole source domain.
Applying the criterion to the radial map leads to Theorem~\ref{thm:local} for a general flat coframe.

\subsection*{The local degree criterion}
Let $(E,\gamma)$ be a cotangent structure on a Lipschitz $n$-manifold $M$ in the sense of Heinonen and Keith \cite[\S8.3]{heinonen-keith}.
The rank-$n$ Lipschitz bundle $E$ carries a map $\gamma$ from its locally Lipschitz sections to Whitney flat one-forms, linear over locally Lipschitz functions.
For a local frame $s_1,\ldots,s_n$, put $\rho_i=\gamma(s_i)$.
Both $\rho_i$ and its distributional exterior derivative have locally essentially bounded coefficients.
In compatibly oriented coordinates and frames, the determinant of the coframe matrix has a positive essential lower bound on compact subsets.
Local orientations near the point under consideration suffice for the local theorems.
Sullivan's definition further requires a local torsion-free connection with Whitney flat connection forms \cite[p.~329]{sullivan1995}.

Fix a Lipschitz inner product on $E$ and a local spin structure on $E$, and write $S$ for the complex spinor bundle.
An oriented orthonormal frame gives the measurable metric $g=\sum_i\rho_i\otimes\rho_i$ with volume measure $\mu$.
By Lemma~\ref{lem:metric-connection}, the Cartan structure equations in the distributional sense determine a unique torsion-free metric connection with locally essentially bounded coefficients.
Its spin lift gives the Dirac operator $D_E$ in~\eqref{eq:2.4}.
On a convex coordinate ball about $p$, radial integration of the same coframe defines
\[
 F_p(x)=\left(\int_{[p,x]}\rho_1,\ldots,\int_{[p,x]}\rho_n\right).
\]
Each integral evaluates the flat cochain represented by $\rho_i$ on $[p,x]$.
By Lemma~\ref{lem:radial-degree}, $F_p$ has bounded length distortion on a smaller ball.
We write $i(F_p,p)$ for its local index at $p$, which equals the local topological degree for an orientation-preserving map.

On an open set $V$, take $\operatorname{Lip}_c(V;S)$ as the initial domain of $D_E$ in $L^2(V;S,\mu)$.
We denote the closure of this initial operator by $D_{\min}(V)$ and its Hilbert-space adjoint by $D_{\max}(V)$.
We use the same notation for other Dirac operators when the underlying operator is clear from the context, and omit the argument $V$ when the open set is understood, in particular for the global realizations on $M$.
Thus $D_{\min}(V)u=f$ precisely when there is a sequence $\varphi_j\in\operatorname{Lip}_c(V;S)$ such that $\varphi_j\to u$ and $D_E\varphi_j\to f$ in $L^2(V;S,\mu)$.
For an operator $T$, we write $\operatorname{Dom}T$ for its domain.
In this notation, essential self-adjointness relative to the boundary on $V$ means that every compactly supported element of $\operatorname{Dom}D_{\max}(V)$ belongs to $\operatorname{Dom}D_{\min}(V)$.
We call this inclusion the \emph{relative domain condition}.
A condition holds near $p$ if it holds on some open neighborhood of $p$.
On an open set $W$, the equation $D_Eu=f$ holds weakly if $(u,D_E\varphi)_\mu=(f,\varphi)_\mu$ for every $\varphi\in\operatorname{Lip}_c(W;S)$.

\begin{theorem}\label{thm:local}
Let $p$ be an interior point of a Lipschitz $n$-manifold, $n\geq1$, with a cotangent structure $(E,\gamma)$ as above. Fix a Lipschitz inner product on $E$ and a local spin structure near $p$. The following conditions are equivalent.
\begin{enumerate}
\item $D_E$ is essentially self-adjoint relative to the boundary near $p$.
\item There is a neighborhood $V$ of $p$ such that, for every open $W\subseteq V$ and all $u,f\in L^2_{\mathrm{loc}}(W;S)$ satisfying $D_Eu=f$ weakly, one has $u\in W^{1,2}_{\mathrm{loc}}(W;S)$.
\item The radial map $F_p$ has local degree one at $p$, equivalently, it is a homeomorphism onto its image on a neighborhood of $p$.
\end{enumerate}
With compatible local orientations, the positive integer $i(E,\gamma,p)=i(F_p,p)$ is independent of the chart and Lipschitz frame. The equivalence holds for every choice of the inner product and local spin structure.
\end{theorem}

A single nondegenerate flat coframe on a Euclidean domain fits this statement with $E$ trivial.
For a cotangent structure in Sullivan's sense, $i(E,\gamma,p)$ is his local degree.

\begin{corollary}\label{cor:smoothing}
A closed oriented Lipschitz manifold $M$ admits a compatible smoothing if and only if it carries a cotangent structure $(E,\gamma)$ in the sense of Heinonen and Keith and a Lipschitz inner product on $E$ for which the local spin Dirac operators are essentially self-adjoint relative to the boundary near every point.
In particular, Conjecture~\ref{conj:sullivan-smoothability} holds.
For each such pair and each $\varepsilon>0$, there are a compatible smoothing $\sigma$ and an oriented Lipschitz bundle isomorphism $b:E\to T^*M_\sigma$ over $M$, called the \emph{comparison map}, such that
\[
 \|\gamma_\sigma\circ b-\gamma\|_{L^\infty}<\varepsilon .
\]
Here $\gamma_\sigma$ is the inclusion of cotangent sections into measurable one-forms in the original Lipschitz charts.
The norm is the essential supremum of the fiberwise operator norm for fixed background metrics.
\end{corollary}

Under the hypothesis of Conjecture~\ref{conj:sullivan-smoothability}, Theorem~\ref{thm:local} forces the local degree to be one at every point.
For a cotangent structure in Sullivan's sense, his approximation theorem now supplies a compatible smoothing \cite[Theorem~2]{sullivan1995}.
Under the more general hypotheses of Heinonen and Keith, Proposition~\ref{prop:degree-one-approximation} constructs the smoothing and the comparison map in Corollary~\ref{cor:smoothing}.
The estimate uses Sullivan's notion of closeness \cite[p.~331]{sullivan1995}, and both the smoothing and the comparison map may depend on $\varepsilon$.

Conversely, the cotangent structure induced by a compatible smoothing has degree one in every smooth chart, so its local spin Dirac operators are essentially self-adjoint relative to the boundary.
Both directions of Corollary~\ref{cor:smoothing} use only local spin structures.
When $E$ has a global spin structure, the same local argument also determines the domain of the operator on the closed manifold.

\begin{corollary}\label{cor:global}
Let $M$ be a closed oriented Lipschitz manifold, and let $(E,\gamma)$ be a cotangent structure in the sense of Heinonen and Keith. Fix a Lipschitz inner product on $E$. Assume that $E$ admits a global spin structure, and fix one. The closure of $D_E$ on Lipschitz spinors has domain $W^{1,2}(M;S)$. It is self-adjoint if and only if $i(E,\gamma,p)=1$ for every $p\in M$. In this case it has compact resolvent and $M$ admits a compatible smoothing.
\end{corollary}

\subsection*{How essential self-adjointness detects branching}
A continuous, open, discrete map $F$ between oriented Euclidean domains is called \emph{orientation-preserving} (or \emph{sense-preserving}) if its local topological degree is positive at every point of its domain.
Such a map has \emph{bounded length distortion} with constant $L\geq1$ (abbreviated $L$-BLD) if
$L^{-1}\ell(\alpha)\leq\ell(F\circ\alpha)\leq L\ell(\alpha)$ for every path $\alpha$, including paths of infinite length.
For $n\geq2$, a locally Lipschitz map between domains in $\mathbb R^n$ with positive Jacobian and singular values in $[L^{-1},L]$ almost everywhere is $L$-BLD and hence open and discrete.
Conversely, an orientation-preserving $L$-BLD map has these differential properties \cite[\S2, Theorem~2.16]{martio-vaisala}.
In dimension one the equivalence follows by integration.

\begin{theorem}\label{thm:bld}
Let $F:U\to\mathbb R^n$ be an orientation-preserving BLD map on a Euclidean domain, and let $p\in U$. Let $D_F$ be the spin Dirac operator associated with the exact coframe $(\mathrm dF_1,\ldots,\mathrm dF_n)$, acting on the pullback under $F$ of the standard Euclidean spinor bundle. Then $D_F$ is essentially self-adjoint relative to the boundary near $p$ if and only if $F$ is a local homeomorphism near $p$.
\end{theorem}

The standard trivialization of the Euclidean spinor bundle identifies its pullback with $U\times\Sigma_n$, where $\Sigma_n$ is the complex spin module described in \S\ref{subsec:spin-connection}.
Choose a ball $B$ about $p$ with closure in a neighborhood where $D_F$ satisfies the relative domain condition. The Dirichlet Laplacian for the pullback metric $g=F^*g_{\mathrm{Eucl}}$ has an orthonormal eigenbasis in $L^2(B,\mu)$. Each eigenfunction is a nonzero $h\in W^{1,2}_0(B)$ that solves $-\Delta_g h=\lambda h$ in the weak sense of \eqref{eq:weak-laplace}.

For a compactly supported Lipschitz spinor $u$, identity~\eqref{eq:2.7} expresses $\|D_Fu\|_{L^2(\mu)}^2$ as the sum of the Dirichlet energies of its components.
Given a Dirichlet eigenfunction $h$ and a constant spinor $s\in\Sigma_n$, put $w_s=D_F(hs)$.
The weak eigenvalue equation~\eqref{eq:weak-laplace} and the energy identity~\eqref{eq:2.7} give $D_Fw_s=\lambda hs$ weakly across the branch set.
By Lemma~\ref{lem:interior-regularity}, $w_s$ belongs to $W^{1,2}_{\mathrm{loc}}$.
Applying \eqref{eq:2.7} once more and varying $s$, we find that each derivative $X_jh$ along the frame dual to $\mathrm dF$ satisfies $-\Delta_g(X_jh)=\lambda X_jh$ weakly in $B$ (Proposition~\ref{prop:3.1}).
Iteration gives factorial bounds in which the eigenvalue enters only through a multiplicative constant independent of the order of differentiation (Lemma~\ref{lem:3.2}).
The resulting Taylor series factors each eigenfunction analytically through $F$ on a smaller ball whose radius is independent of the eigenvalue.

The eigenfunctions restricted to this ball have dense span in $L^2$.
Since pullback has closed range for the pushforward measure, every $L^2$ function on the ball factors through $F$ almost everywhere.
If two distinct points had the same image, we could take the indicator of one of two disjoint open neighborhoods of these points.
By openness and the area formula, its factor would have to equal both zero and one almost everywhere on an open subset of the target.
Thus $F$ is locally injective.
For the converse, wherever $F$ is a local homeomorphism, pullback by a local bi-Lipschitz restriction of $F$ identifies the Euclidean Dirac operator with $D_F$.

For a general flat coframe $\rho=(\rho_1,\ldots,\rho_n)$, Stokes' formula on triangles gives $\|\mathrm dF_p-\rho\|_{L^\infty(B(p,r))}=O(r)$.
Lemma~\ref{lem:2.2} controls first derivatives on the minimal domain.
In Lemma~\ref{lem:block-perturbation} we treat the minimal operator and its adjoint together in the self-adjoint block operator $\mathcal T$ of~\eqref{eq:block-operators}.
By Proposition~\ref{prop:coframe-comparison}, the relative domain condition holds near $p$ for $\rho$ if and only if it holds there for $\mathrm dF_p$.
On a closed oriented manifold of dimension at least three with a global spin structure on $E$, a single point at which the local degree exceeds one suffices to make $\operatorname{Dom}D_{\max}/\operatorname{Dom}D_{\min}$ infinite-dimensional (Corollary~\ref{cor:domain-defects}).

Chou considered a compact spin space whose isolated singularity has a punctured neighborhood isometric to a truncated metric cone over a smooth closed spin link.
He proved that the Dirac operator on smooth spinors compactly supported in the regular part is essentially self-adjoint precisely when the spectrum of the link Dirac operator misses $(-1/2,1/2)$ \cite[Theorem~3.2 and Remark~3.3(1)]{chou-cone}.
On a closed oriented normal pseudomanifold of piecewise constant curvature $K\geq0$ with a regular spin structure on the nonsingular part, his criterion is that each codimension-two link have length at most $2\pi$.
Regularity requires the spin structure on each link circle to bound a disk \cite[Proposition~2.1 and Theorem~2.2]{chou}.

Sullivan formulated essential self-adjointness relative to the boundary as a local analytic condition in his smoothability conjecture.
He also noted that odd winding can obstruct self-adjointness even when the spin structure on the punctured disk extends across the origin \cite[p.~333]{sullivan1995}.
For the winding map $F(r,\theta)=(r,3\theta)$, take as the initial domain of $D_F$ the compactly supported Lipschitz spinors defined across the branch set in the standard trivialization of the pullback spinor bundle, as in Theorem~\ref{thm:bld}.
Example~\ref{ex:4.2} constructs a compactly supported spinor in $\operatorname{Dom}D_{\max}\setminus\operatorname{Dom}D_{\min}$ for $D_F$.
The winding map is not a local homeomorphism at the origin, so Theorem~\ref{thm:bld} shows that $D_F$ fails the relative domain condition there.

\subsection*{The spin fundamental class}
Sullivan included an index formula among the properties he expected of the spin Dirac operator \cite[p.~332]{sullivan1995}.
Suppose the cotangent structure has degree one everywhere.
Choose a smoothing $\sigma$ and a comparison map $b$ as in Corollary~\ref{cor:smoothing}.
For the fiber metrics chosen in \S\ref{subsec:spinor-identifications}, the orientation-preserving isometry in the polar decomposition of $b$ transports the given spin structure to $M_\sigma$.
Multiplication by continuous functions on the common underlying space lets us compare the analytic $K$-homology classes of the given Dirac operator and the smooth Dirac operator in $K_i(M)=KK_i(C(M),\mathbb C)$.

\begin{theorem}\label{thm:index}
Let $M$ be closed and oriented of dimension $n\geq1$.
Let $(E,\gamma)$ be a cotangent structure on $M$ in the sense of Heinonen and Keith.
Fix a Lipschitz inner product on $E$.
Assume that $E$ admits a global spin structure, and fix one.
Suppose also that $i(E,\gamma,p)=1$ for every $p\in M$.
For every pair $(\sigma,b)$ as in Corollary~\ref{cor:smoothing} with $\|\gamma_\sigma\circ b-\gamma\|_{L^\infty}$ sufficiently small, the class in $K_{n\bmod 2}(M)$ defined by the self-adjoint closure of $D_E$ is the spin fundamental class of $M_\sigma$ with the transported spin structure.
The smallness bound depends only on the given cotangent structure, inner product, and fixed norms and finite trivializing cover; it is independent of the twisting bundle and connection considered below.
More generally, let $\mathcal{V}$ be a positive-rank Lipschitz Hermitian vector bundle with a metric connection whose one-forms in Lipschitz unitary frames are locally essentially bounded.
The closure $D_{E,\mathcal{V},\min}$ of the twisted Dirac operator $D_{E,\mathcal{V}}$ on $\operatorname{Lip}(M;S\otimes\mathcal{V})$ represents the smooth spin fundamental class twisted by $[\mathcal{V}]\in K^0(M)$, the class of the underlying complex bundle.
In even dimension its positive chiral part is Fredholm and
\begin{equation}\label{eq:1.1}
 \operatorname{ind}D_{E,\mathcal{V},\min}^{+}
 =\big\langle\widehat A(TM_\sigma)\operatorname{ch}(\mathcal{V}),[M]\big\rangle .
\end{equation}
\end{theorem}

Proposition~\ref{prop:degree-one-approximation} constructs the smoothing $\sigma$ and the comparison map $b$ by modifying the radial coordinates in families so that their transition maps are smooth.
The construction controls the error in the differentials at each stage and uses a bounded number of stages as the cover is refined.
After identifying the spinor bundles, we multiply the smooth operator by the volume ratio to make it symmetric on the original Hilbert space.
The coframe estimate controls the difference of principal symbols on the common Sobolev domain and yields a homotopy to this weighted operator.
A second homotopy removes the weight.
The resolvent formula~\eqref{eq:weighted-resolvents} allows the domain to vary along this homotopy even when the volume ratio is merely measurable.

For a differential operator initially defined on smooth compactly supported sections, Bandara and Saratchandran characterize essential self-adjointness by a negligible-boundary condition, assuming symmetry and interior regularity.
Under their hypotheses, completeness implies essential self-adjointness \cite[\S2.6, (A2), Theorems~2.8 and~2.11]{bandara-saratchandran}.
For the first power, the local content of their regularity assumption is the interior Sobolev regularity in Theorem~\ref{thm:local}(2).
On closed oriented Lipschitz Riemannian manifolds, Teleman proved a Hodge decomposition and, in even dimension, constructed a Fredholm twisted signature operator with Lipschitz-invariant index.
In dimensions divisible by four, the untwisted index is the signature \cite[Theorems~4.1, 5.3 and~13.1, Corollary~7.1]{teleman}.
Hilsum constructed a signature class in $K$-homology for a class of low-regularity structures \cite{hilsum}.
For closed even-dimensional smooth spin manifolds with a $W^{1,p}$ metric, $p>n$, Cecchini, Hanke and Schick proved the spin Dirac index formula with a Lipschitz Hermitian twisting bundle \cite[Propositions~4.6--4.7 and Theorem~4.8]{chs}.
The coframe in Theorem~\ref{thm:index} can have discontinuous coefficients in the original charts, as can the differential of a bi-Lipschitz map.
Here the local degree determines interior Sobolev regularity, and comparison with the spin Dirac operator of $M_\sigma$ identifies the class of the given operator in both even and odd dimensions.

\subsection*{What smooth approximation determines}
Sullivan conjectured that every cotangent structure of local degree one in his sense is induced by a compatible smoothing \cite[remark following Theorem~2, p.~331]{sullivan1995}.
In the notation of Corollary~\ref{cor:smoothing}, this asks for a smoothing $\sigma$ and a comparison map $b$ with $\gamma_\sigma b=\gamma$ almost everywhere. The corollary makes the error arbitrarily small.
A prescribed fiber metric raises a further question: can a compatible smoothing realize the induced Riemannian metric exactly?
The usual cotangent bundle of the two-torus admits a fiber metric for which the spin Dirac operator is essentially self-adjoint.
The resulting Riemannian metric has a jump in Gaussian curvature that rules out exact realization by a smooth metric.

\begin{theorem}\label{thm:exactmetric}\label{prop:8.1}\label{prop:exactmetric}
On the standard two-torus $M$, with the spin structure induced by its standard global framing, there is a $C^{1,1}$ Riemannian metric $g$ whose spin Dirac operator is essentially self-adjoint on Lipschitz spinors.
No bi-Lipschitz homeomorphism $\Phi:M\to M'$ onto a smooth Riemannian manifold $(M',g')$ satisfies $g=\Phi^*g'$ almost everywhere.
Write $D$ for the self-adjoint closure of the spin Dirac operator of $g$.
For any bi-Lipschitz homeomorphism $\Phi:M\to M'$ onto a smooth spin manifold $(M',g')$, let $D'$ denote the self-adjoint closure of its spin Dirac operator.
There is no unitary $\mathcal U_\Phi:L^2(M';S')\to L^2(M;S)$ such that
\[
 \mathcal U_\Phi(\operatorname{Dom}D')=\operatorname{Dom}D,\qquad
 D\mathcal U_\Phi=\mathcal U_\Phi D'\quad\text{on }\operatorname{Dom}D',
\]
and
\[
 \mathcal U_\Phi(fv)=(f\circ\Phi)\mathcal U_\Phi v
 \quad\text{for }f\in C(M'),\ v\in L^2(M';S').
\]
Here $S$ and $S'$ are the respective spinor bundles.
\end{theorem}

Sullivan later conjectured that a locally Euclidean metric or conformal gauge carrying an appropriate Dirac package contains a smooth structure \cite[pp.~3--4 of the author's version]{sullivan1999}.
For a fixed cotangent structure in a Lipschitz atlas, the approximation in Corollary~\ref{cor:smoothing} also determines a diffeomorphism type.

\begin{corollary}\label{cor:approximation-type}
Let $(E,\gamma)$ be a cotangent structure in the sense of Heinonen and Keith on a closed oriented Lipschitz manifold $M$. Suppose the equivalent conditions of Theorem~\ref{thm:local} hold at every point. There are $\varepsilon_0>0$ and a diffeomorphism type $\mathcal S$ with the following property. For each $0<\varepsilon<\varepsilon_0$, the compatible smoothings $\sigma$ admitting an oriented Lipschitz bundle isomorphism $b:E\to T^*M_\sigma$ with
\[
 \|\gamma_\sigma b-\gamma\|_{L^\infty}<\varepsilon
\]
form a nonempty family, and every member has diffeomorphism type $\mathcal S$.
\end{corollary}

Theorem~\ref{thm:local} identifies the relative domain condition with degree one, and Corollary~\ref{cor:smoothing} supplies approximations of arbitrarily small error.
Two sufficiently close approximations of the given pair carry smooth Riemannian metrics for which the identity has bi-Lipschitz constant close to one. Shikata's theorem then gives a diffeomorphism \cite[Theorem~1, pp.~65 and~79]{shikata1966}.

Any exact realization of $(E,\gamma)$ has this diffeomorphism type, since its approximation error is zero.
Can this diffeomorphism type be recovered from the Dirac package in a locally Euclidean conformal gauge, independently of the choice of Lipschitz presentation?

\subsection*{Structure of the paper}
In \S\ref{sec:2} we construct the spin Dirac operator of a flat coframe and identify its minimal domain by a graph norm estimate.
In \S\ref{sec:branching} we prove Theorem~\ref{thm:bld} for maps $F$ of bounded length distortion.
Under the relative domain condition for $D_F$, bounds on iterated derivatives give a common smaller ball on which each Dirichlet eigenfunction $h$ has the form $G_h\circ F$, with $G_h$ real analytic.
We use this factorization and completeness of the Dirichlet eigenfunctions to prove local injectivity.

In \S\ref{sec:comparison} we prove that the Dirac operators of sufficiently close coframes satisfy the relative domain condition near the same points.
In \S\ref{sec:degree-smoothability} we apply this result to the radial map to characterize local degree one. On a closed oriented manifold, degree one at every point yields smooth approximations of the cotangent structure, and sufficiently close approximations have the same diffeomorphism type.
If $E$ has a global spin structure and the dimension is at least three, we show that one point at which the local degree exceeds one already makes $\operatorname{Dom}D_{\max}/\operatorname{Dom}D_{\min}$ infinite-dimensional.

In \S\ref{sec:spinclass} we identify the class defined by the self-adjoint closure of $D_E$ with the spin fundamental class of a sufficiently close smoothing and prove the twisted index formula.
In \S\ref{sec:exactmetric} we construct a $C^{1,1}$ metric on the two-torus whose spin Dirac operator is essentially self-adjoint. A jump in its Gaussian curvature obstructs exact realization by a smooth metric.
Commutators with multiplication by Lipschitz functions then recover the metric and yield the operator assertion of Theorem~\ref{thm:exactmetric}.

\subsection*{Conventions}
All complex inner products are conjugate linear in the first entry.
For a measurable section, support means the complement of the largest open set on which the section vanishes almost everywhere.
We define Sobolev spaces of spinors in Lipschitz coordinates and bundle trivializations.
Norms of measurable coefficient fields in $L^\infty$ are essential suprema of their pointwise norms; for coefficient matrices we use the operator norm unless specified otherwise.
We take $-\Delta_g$ to be the nonnegative Laplace--Beltrami operator.
For a locally Lipschitz map $F$ between Euclidean domains, we write $DF$ for its weak Jacobian matrix, distinguishing it from the spin Dirac operator $D_F$ associated with the exact coframe $(\mathrm dF_1,\ldots,\mathrm dF_n)$.

For the geometric Clifford action on the complex spin module $\Sigma_n$ of dimension $2^{\lfloor n/2\rfloor}$ we use the negative sign convention for Clifford multiplication \cite[Ch.~I]{lawson-michelsohn}: in an oriented orthonormal frame the Clifford matrices satisfy
\[
 c_i^*=-c_i,\qquad c_ic_j+c_jc_i=-2\delta_{ij}\operatorname{Id}.
\]
In even dimension we use both chiral summands, with grading $i^{n/2}c_1\cdots c_n$. In odd dimension we choose the irreducible action for which $i^{(n+1)/2}c_1\cdots c_n=\operatorname{Id}$. For graded $KK$-theory, we use $\mathrm{Cl}_1$ for the complex graded Clifford algebra generated by an odd element $\mathbf e$ with $\mathbf e^*=\mathbf e$ and $\mathbf e^2=1$. This is the positive sign convention used for the odd cycles in \S\ref{subsec:kasparov-homotopies}.

\subsection*{Acknowledgments and AI declaration}
The author thanks Dennis Sullivan for introducing him to this conjecture and explaining some of the foundational ideas in the theory of Lipschitz manifolds in 2013, during his first year of graduate study at Stony Brook University. The question has sustained his interest in manifold topology ever since.

In the course of this work, the author studied some of the more specialized analytic techniques needed in the proofs through discussions with ChatGPT 6 Astra and by reading relevant references that the model helped him identify. He proposed the proof strategy and used the model to help check the arguments, develop some of the estimates in \S\ref{subsec:analytic-factorization}, and make grammatical edits to the manuscript. The author subsequently revised the final manuscript and takes full responsibility for its mathematical content.
\section{The spin Dirac operator of a flat coframe}\label{sec:2}

Starting from a coframe with locally bounded coefficients and exterior derivatives, we use the Cartan equations to construct the spin Dirac operator and prove its symmetry with respect to the volume measure induced by the coframe.
A graph norm estimate identifies its minimal domain, including at branch points.
For exact coframes this estimate follows from identity~\eqref{eq:2.7}.
In \S\ref{subsec:scalar-derivatives}, under the relative domain condition, we combine this identity with Lemma~\ref{lem:interior-regularity} to show that derivatives of weak solutions along the dual frame satisfy the same weak Laplace eigenvalue equation.

\subsection{The spin lift of the metric connection}\label{subsec:spin-connection}
Let $M$ be a Lipschitz $n$-manifold. A measurable $k$-form $\alpha$ on an open set $U\subset M$ is called \emph{Whitney flat} if, in Lipschitz coordinates, both $\alpha$ and its distributional exterior derivative $\mathrm d\alpha$ have locally essentially bounded coefficients.
We write $\Omega^1_{\mathrm{flat}}(U)$ for the space of Whitney flat one-forms, identified up to equality almost everywhere.
A coframe $\rho=(\rho_1,\ldots,\rho_n)$ is called \emph{flat} if each $\rho_i$ is Whitney flat.

\begin{lemma}\label{lem:weak-leibniz}
Let $U\subset\mathbb R^n$ be open, let $\beta$ be a Whitney flat differential form on $U$, and let $\alpha$ be a $k$-form such that $\alpha,\mathrm d\alpha\in L^p_{\mathrm{loc}}(U)$ for some $1\le p\le\infty$, with the exterior derivative taken in distributions. The forms may be complex-valued.
Then $\alpha\wedge\beta$ and its distributional exterior derivative belong to $L^p_{\mathrm{loc}}(U)$, and
\[
 \mathrm d(\alpha\wedge\beta)=\mathrm d\alpha\wedge\beta+(-1)^k\alpha\wedge\mathrm d\beta .
\]
In particular, the wedge product of two Whitney flat forms is Whitney flat.
\end{lemma}

\begin{proof}
On any relatively compact open subset of $U$, mollify both forms with a smooth approximate identity of sufficiently small support. Exterior differentiation commutes with mollification. The regularizations of $\beta$ and $\mathrm d\beta$ are uniformly bounded and converge almost everywhere, while those of $\alpha$ and $\mathrm d\alpha$ converge in $L^1_{\mathrm{loc}}$, also when $p=\infty$.
If $a_\varepsilon\to a$ in $L^1$ and $b_\varepsilon\to b$ almost everywhere with a uniform $L^\infty$ bound, then $a_\varepsilon\wedge b_\varepsilon\to a\wedge b$ in $L^1$: subtract $a\wedge b_\varepsilon$ and apply dominated convergence to $a\wedge(b_\varepsilon-b)$.
Thus we may pass to the limit in the graded Leibniz rule for the regularizations in distributions. The claimed $L^p_{\mathrm{loc}}$ bounds follow from the formula and the local boundedness of $\beta$ and $\mathrm d\beta$.
\end{proof}

\begin{definition}\label{def:cotangent-structure}
On an oriented Lipschitz $n$-manifold $M$, a \emph{cotangent structure} $(E,\gamma)$ in the sense of Heinonen and Keith \cite[\S8.3, (8.11)]{heinonen-keith} consists of an oriented rank-$n$ Lipschitz vector bundle $E$ and a family of maps
\[
 \gamma_U\colon \operatorname{Lip}_{\mathrm{loc}}(U;E)\longrightarrow \Omega^1_{\mathrm{flat}}(U),
 \qquad U\subset M\text{ open},
\]
where the domain consists of the locally Lipschitz sections of $E$ over $U$.
The maps commute with restriction and are linear over locally Lipschitz functions on $U$.
In oriented coordinates $x=(x^1,\ldots,x^n)$ and a positively oriented Lipschitz frame $s_1,\ldots,s_n$ on $U$, write
\[
 \rho_i=\gamma_U(s_i)=\sum_a H_{ia}\,\mathrm dx^a,\qquad
 \gamma_U\Bigl(\sum_i f_i s_i\Bigr)=\sum_i f_i\rho_i .
\]
We call $H=(H_{ia})$ the coefficient matrix of the coframe $\rho=(\rho_1,\ldots,\rho_n)$ in the chosen coordinates.
We require $\operatorname*{ess\,inf}_{K}\det H>0$ for every compact $K\subset U$ in each such chart and frame.
\end{definition}

For the local results of Theorem~\ref{thm:local}, we choose orientations on a neighborhood of the point in question.
Almost everywhere in the chart, the assignment $s_i(p)\mapsto\rho_i(p)$ gives a linear isomorphism from $E_p$ to $T^*_{x(p)}\mathbb R^n$ with matrix $H(p)^T$.
In particular, $\gamma_U$ is injective on sections.
By Lemma~\ref{lem:weak-leibniz}, the $L^\infty$ norms of $\gamma_U(\sum_i f_i s_i)$ and its exterior derivative on relatively compact coordinate neighborhoods are bounded in terms of the Lipschitz norms of the $f_i$ and the $L^\infty$ bounds for $\rho_i$ and $\mathrm d\rho_i$.

Fix a Lipschitz inner product on $E$. Choose an oriented Lipschitz coordinate chart $x:U\to x(U)\subset\mathbb R^n$ on which $E$ has a positively oriented Lipschitz orthonormal frame $s_1,\ldots,s_n$.
Throughout this section we work on a coordinate ball $V\Subset U$, the inverse image under $x$ of an open Euclidean ball with closure in $x(U)$.
With $\rho_i=\gamma(s_i)$, the induced metric is $g=\sum_i\rho_i\otimes\rho_i$. The dual frame and oriented volume form are
\begin{equation}\label{eq:2.1}
 X_i=\sum_a(H^{-1})_{ai}\partial_a,\qquad
 \mu=\rho_1\wedge\cdots\wedge\rho_n=(\det H)\,\mathrm dx .
\end{equation}
We also write $\mu$ for the corresponding positive measure.
The bounds on $H$ and $\det H$ imply that $H^{-1}$ and $(\det H)^{-1}$ are essentially bounded on $V$.
For a Sobolev function $h$, we write $X_i h=\mathrm dh(X_i)$ for the almost-everywhere evaluation of its weak differential.

\begin{lemma}\label{lem:metric-connection}
The cotangent structure and the chosen inner product determine a unique metric connection $\nabla$ on $E$ that is torsion free relative to $\gamma$, up to equality almost everywhere.
In a Lipschitz orthonormal frame, its connection forms $\omega_{ab}$, given by $\nabla s_b=\sum_a\omega_{ab}\otimes s_a$, have locally essentially bounded coefficients.
They are characterized by skew symmetry $\omega_{ab}=-\omega_{ba}$ and the distributional Cartan equations
\begin{equation}\label{eq:2.2}
 \mathrm d\rho_a=-\sum_b\omega_{ab}\wedge\rho_b .
\end{equation}
\end{lemma}

\begin{proof}
In an orthonormal frame, skew symmetry expresses metric compatibility, and \eqref{eq:2.2} is the torsion-free condition with respect to $\gamma$.
Set $C^k_{ij}=-\mathrm d\rho_k(X_i,X_j)$. Evaluating \eqref{eq:2.2} on $X_i,X_j$ gives $C^k_{ij}=\omega_{kj}(X_i)-\omega_{ki}(X_j)$ almost everywhere.
Combining the cyclic permutations and using skew symmetry gives
\begin{equation}\label{eq:2.3}
 2\omega_{kj}(X_i)=C^k_{ij}-C^i_{jk}+C^j_{ki}.
\end{equation}
This determines $\omega$ uniquely. Conversely, the right side is skew in $k,j$, and antisymmetrizing in $i,j$ recovers \eqref{eq:2.2}.
Since $\mathrm d\rho_k$, $X_i$, and $\rho_i$ are locally essentially bounded, so are the one-forms $\omega_{kj}=\sum_i\omega_{kj}(X_i)\rho_i$.

On an overlap write $\rho'=R\rho$ for the Lipschitz change of oriented orthonormal frame.
Applying Lemma~\ref{lem:weak-leibniz} entrywise gives $\mathrm d\rho'=-(R\omega R^{-1}-\mathrm dR\,R^{-1})\wedge\rho'$.
The matrix in parentheses is skew because $R$ is orthogonal. Uniqueness therefore gives the connection transformation law $\omega'=R\omega R^{-1}-\mathrm dR\,R^{-1}$.
Pullback by a bi-Lipschitz coordinate change preserves flat forms and commutes with exterior differentiation \cite[\S3.1]{heinonen-keith}.
The local formulas thus agree on overlaps and define a connection on Lipschitz sections by the Leibniz rule.
\end{proof}

Sullivan's definition of a cotangent structure requires a local torsion-free connection with Whitney flat connection forms \cite[p.~329]{sullivan1995}.
Write $\widetilde\omega$ for the matrix of such a connection in the orthonormal frame. Its torsion condition gives $\mathrm d\rho_a=\sum_b\widetilde\omega_{ba}\wedge\rho_b$.
If it preserves the chosen inner product, skew symmetry turns this identity into \eqref{eq:2.2}, so Lemma~\ref{lem:metric-connection} identifies the connection with $\nabla$ almost everywhere.
Their lifts to the same local spin structure therefore give the same Dirac operator on compactly supported Lipschitz spinors and hence the same minimal and maximal domains.
For the spin Dirac operator in Conjecture~\ref{conj:sullivan-smoothability}, we use the torsion-free metric connection relative to $\gamma$ constructed in Lemma~\ref{lem:metric-connection}.
Taking the skew part of a torsion-free connection can produce nonzero torsion, as the following example shows.

\begin{example}\label{ex:connection-regularity}
For the spin Dirac operator Sullivan suggests taking the skew part of a torsion-free connection in an orthonormal frame \cite[pp.~332--333]{sullivan1995}.
On the plane with its standard cotangent structure, set $a(x)=2+|x|$ and choose the inner product for which $\rho_1=\mathrm dx$ and $\rho_2=a\,\mathrm dy$ are orthonormal.
The connection making $\mathrm dx,\mathrm dy$ parallel is torsion-free. In the frame $\rho_1,\rho_2$ its matrix is $\operatorname{diag}(0,\mathrm d\log a)$, whose entries are Whitney flat.
Its skew part vanishes. The resulting metric connection therefore violates \eqref{eq:2.2} wherever $\mathrm d\rho_2=a'\,\mathrm dx\wedge\mathrm dy$ is nonzero.

For the torsion-free metric connection, the first Cartan equation forces $\omega_{21}=-\omega_{12}$ to be a multiple of $\mathrm dy$.
The second gives $-\omega_{21}\wedge\mathrm dx=a'\,\mathrm dx\wedge\mathrm dy$, hence
\[
 \omega_{21}=\operatorname{sgn}(x)\,\mathrm dy,\qquad
 \mathrm d\omega_{21}=2\delta_0(x)\,\mathrm dx\wedge\mathrm dy .
\]
The connection form $\omega_{21}$ is bounded. Its exterior derivative is twice the one-dimensional Hausdorff measure on the line $x=0$, so $\omega_{21}$ fails to be Whitney flat.
Here $\omega\wedge\omega=0$, so the distributional curvature matrix is $\mathrm d\omega$.
\end{example}

\noindent\emph{The spin Dirac operator.}
The local bound on the connection forms in Lemma~\ref{lem:metric-connection} suffices to define the spin Dirac operator on Lipschitz spinors.
Choose a spin structure on $E|_V$. Lifting the orthonormal frame to a spin frame identifies the complex spinor bundle $S$ over $V$ with $V\times\Sigma_n$.
Let $c_i$ denote Clifford multiplication by $s_i$ on $\Sigma_n$, with the conventions in \S\ref{sec:1}.
Applying the differential of the spin representation \cite[Ch.~II, Theorem~4.14]{lawson-michelsohn} to $\omega$ gives the spin connection form $A$.
The resulting Dirac operator acts on compactly supported Lipschitz spinors by
\begin{equation}\label{eq:2.4}
 A=\tfrac14\sum_{a,b}\omega_{ba}\,c_ac_b,\qquad
 D_Eu=\sum_i c_i\bigl(X_i u+A(X_i)u\bigr).
\end{equation}
The one-form $A$ takes values in skew-adjoint endomorphisms.
For each fixed $i$, the Clifford relations give $[c_ac_b,c_i]=2(\delta_{ai}c_b-\delta_{bi}c_a)$.
Using \eqref{eq:2.4} and $\omega_{ab}=-\omega_{ba}$, we obtain the Clifford commutator identity
\begin{equation}\label{eq:clifford-commutator}
 [A,c_i]=\tfrac14\sum_{a,b}\omega_{ba}[c_ac_b,c_i]
        =\sum_j\omega_{ji}c_j .
\end{equation}

On the overlap of two local orthonormal frames, let $R_S$ be the matrix of the spin lift of $R$ taking the spinor components in the first trivialization to those in the second. It satisfies $R_S c_i R_S^{-1}=\sum_j R_{ji}c_j$.
The spin covering is a local diffeomorphism, so the lift and its matrix $R_S$ are locally Lipschitz.
The almost-everywhere chain rule gives $A'=R_S A R_S^{-1}-\mathrm dR_S\,R_S^{-1}$.
Substituting $X'_i=\sum_j R_{ij}X_j$ into \eqref{eq:2.4} shows that $u\mapsto R_S u$ intertwines the local expressions for the Dirac operator.
This identification is unitary with respect to the volume measure $\mu$ and preserves compactly supported Lipschitz spinors.
It therefore intertwines the closures and adjoints. The chain and product rules also identify $W^{1,2}_{\mathrm{loc}}$ in the two trivializations.

\subsection{The graph norm estimate}\label{subsec:graph-norm}
On the coordinate ball $V$ fixed in \S\ref{subsec:spin-connection}, we compute the distributional divergence of $X_j$ with respect to $\mu$ by taking the exterior derivative of $\iota_{X_j}\mu$.
This avoids differentiating the individual coefficients of $X_j$.
This form is the wedge product of the coframe forms other than $\rho_j$, with sign $(-1)^{j-1}$.
Applying Lemma~\ref{lem:weak-leibniz} to this wedge product gives
\begin{equation}\label{eq:2.5}
 \mathrm d(\iota_{X_j}\mu)=b_j\mu,\qquad b_j=\sum_i\omega_{ij}(X_i).
\end{equation}
Indeed, on differentiating the factor $\rho_i$, only the term $-\omega_{ij}\wedge\rho_j$ of \eqref{eq:2.2} can survive. Reordering the forms gives $\omega_{ij}(X_i)\mu$.

For a compactly supported Lipschitz function $\psi$, applying the same lemma and integrating $\mathrm d(\psi\,\iota_{X_j}\mu)$ gives $\int X_j\psi\,\mathrm d\mu=-\int b_j\psi\,\mathrm d\mu$.
Thus the formal adjoint in $L^2(V;S,\mu)$ of $D_0=\sum_j c_jX_j$ is $D_0+\sum_j b_jc_j$.
Write $D_E=D_0+B$ with $B=\sum_i c_iA(X_i)$.
Evaluating the Clifford commutator identity~\eqref{eq:clifford-commutator} on $X_i$ and summing over $i$, we obtain
\[
 B^*-B=\sum_i[A(X_i),c_i]
       =\sum_{i,j}\omega_{ji}(X_i)c_j=-\sum_j b_jc_j .
\]
When we subtract $D_E$ from its formal adjoint, $B^*-B$ cancels the divergence term $\sum_j b_jc_j$.
Thus $D_E$ is symmetric on $\operatorname{Lip}_c(V;S)$ in $L^2(V;S,\mu)$.
By approximation in local coordinates, $\operatorname{Lip}_c(V;S)$ is dense in $L^2(V;S,\mu)$.

\begin{lemma}\label{lem:2.2}
Let $V$ be a relatively compact coordinate ball in an oriented trivializing chart, with the spin frame of \S\ref{subsec:spin-connection}. Suppose $\|H\|_{L^\infty},\|H^{-1}\|_{L^\infty}\le L$ in operator norm on $V$. For $u\in\operatorname{Lip}_c(V;S)$,
\begin{equation}\label{eq:2.6}
 \|\nabla_x u\|_{L^2(\mathrm dx)}
 \le C(n,L)\|D_Eu\|_{L^2(\mu)}+C_0\|u\|_{L^2(\mu)} .
\end{equation}
Here $\nabla_x u$ denotes the weak partial derivatives of the spinor components in the chosen coordinates. The constant $C_0$ may also depend on the bounds for $\mathrm d\rho_i$ on $V$. If $\rho_i=\mathrm dF_i$ for every $i$, then $D_E=D_F=\sum_i c_iX_i$ in this frame and
\begin{equation}\label{eq:2.7}
 (D_Fu,D_Fv)_\mu=\sum_i(X_i u,X_i v)_\mu
\end{equation}
for $u,v\in W^{1,2}_{\mathrm{loc}}(V;S)$ whenever at least one has compact support in $V$.
The pairings in~\eqref{eq:2.7} are understood as integrals over $V$; compact support of one input makes them finite.
\end{lemma}

\begin{proof}
For compactly supported Lipschitz spinors $u,v$, the diagonal terms in $(D_0u,D_0v)_\mu$ sum to $\sum_i(X_i u,X_i v)_\mu$.
When $i<j$, the identity $c_j^*c_i=-c_i^*c_j$ pairs the two off-diagonal terms.
Their sum is a linear combination, with coefficients from $c_i^*c_j$, of integrals of the form
\[
 \int_V \bigl((X_i\bar f)(X_j h)-(X_j\bar f)(X_i h)\bigr)\,\mathrm d\mu
 =\int_V \mathrm d\bar f\wedge\mathrm dh\wedge\eta_{ij},
\]
where $f,h$ are components of $u,v$ and $\eta_{ij}$ is the wedge product of the remaining coframe forms, with the sign chosen so that $\rho_i\wedge\rho_j\wedge\eta_{ij}=\mu$. Since $f,h$ are Lipschitz and $\mathrm d^2h=0$, Lemma~\ref{lem:weak-leibniz} shows that $\bar f\,\mathrm dh\wedge\eta_{ij}$ is a compactly supported Whitney flat form. Integrating its exterior derivative gives
\[
 \int_V \mathrm d\bar f\wedge\mathrm dh\wedge\eta_{ij}
 =\int_V \bar f\,\mathrm dh\wedge\mathrm d\eta_{ij}.
\]
The last integral has absolute value at most $C\|\mathrm d\eta_{ij}\|_{L^\infty}\|f\|_{L^2(\mathrm dx)}\|\nabla_x h\|_{L^2(\mathrm dx)}$, where the numerical constant depends only on dimension. For $n=2$ the form $\eta_{ij}$ is constant. For $n=1$ there are no off-diagonal terms.

Take $v=u$.
Since $\det H\ge L^{-n}$ and $(X_i h)_i=H^{-T}\nabla_x h$ for a scalar component $h$, we have
\[
 L^{-n-2}\|\nabla_x u\|_{L^2(\mathrm dx)}^2
   \le \sum_i\|X_i u\|_{L^2(\mu)}^2
   \le \|D_0u\|_{L^2(\mu)}^2
       + C_1\,\|u\|_{L^2(\mathrm dx)}\|\nabla_x u\|_{L^2(\mathrm dx)} .
\]
The constant $C_1$ depends only on $n,L$ and the bounds for $\mathrm d\rho_i$, as one sees by applying the exterior derivative to each $\eta_{ij}$.
Young's inequality absorbs half the left side.
Substitute $D_0=D_E-B$ and compare $\mu$ with $\mathrm dx$ to obtain \eqref{eq:2.6}.
Both $C_1$ and $\|B\|_{L^\infty}$ affect only $C_0$ in \eqref{eq:2.6}, not $C(n,L)$. We use this distinction when comparing coframes in Proposition~\ref{prop:coframe-comparison}.

If $\rho_i=\mathrm dF_i$, then every $\mathrm d\rho_i$ vanishes distributionally.
It follows from \eqref{eq:2.3} that $A=0$, and each off-diagonal integral in the preceding calculation vanishes since $\mathrm d\eta_{ij}=0$.
This proves \eqref{eq:2.7} for compactly supported Lipschitz spinors.
When one Sobolev spinor has compact support in $V$, multiply the other by a cutoff equal to one near that support.
Mollification of the two compactly supported spinors now gives the identity by continuity of both sides in the $W^{1,2}$ norms.
\end{proof}

\subsection{A Sobolev criterion for the relative domain condition}\label{subsec:interior-regularity}
On the ball $V$ of Lemma~\ref{lem:2.2}, the bounded coefficients in \eqref{eq:2.4} give the reverse bound $\|D_Eu\|_{L^2(\mu)}\le C\|u\|_{W^{1,2}(V)}$. The graph norm on $\operatorname{Lip}_c(V;S)$ is therefore equivalent to the $W^{1,2}$ norm in the chosen coordinates. Completing this space in either norm gives, in this spin frame,
\[
 \operatorname{Dom}D_{\min}(V)=W^{1,2}_0(V;\Sigma_n).
\]

\begin{definition}\label{def:interior-regularity}
The spin Dirac operator $D_E$ has the \emph{interior regularity property} on $V$ if, for every open $W\subseteq V$ and all $u,f\in L^2_{\mathrm{loc}}(W;S)$, the weak equation
\[
 (u,D_E\phi)_\mu=(f,\phi)_\mu
 \qquad\text{for every }\phi\in\operatorname{Lip}_c(W;S)
\]
implies $u\in W^{1,2}_{\mathrm{loc}}(W;S)$.
\end{definition}

\begin{lemma}\label{lem:interior-regularity}
Let $V$ be a coordinate ball as in Lemma~\ref{lem:2.2}. The spin Dirac operator $D_E$ is essentially self-adjoint relative to the boundary on $V$ if and only if it has the interior regularity property on $V$.
Moreover, if $D_E$ is essentially self-adjoint relative to the boundary on an open set $O$, then, for every open $W\subseteq O$, the same differential expression with initial domain $\operatorname{Lip}_c(W;S)$ is essentially self-adjoint relative to the boundary on $W$.
\end{lemma}

\begin{proof}
Suppose $D_E$ is essentially self-adjoint relative to the boundary on $V$. Let $W,u,f$ be as in Definition~\ref{def:interior-regularity} and choose a real $\chi\in\operatorname{Lip}_c(W)$. The commutator $[D_E,\chi]=\sum_i c_i X_i\chi$ is multiplication by an essentially bounded skew-adjoint endomorphism field. For $\phi\in\operatorname{Lip}_c(V;S)$ the product $\chi\phi$ is a test on $W$, so
\begin{equation}\label{eq:weak-cutoff}
 (\chi u,D_E\phi)_\mu
 =(u,D_E(\chi\phi))_\mu-(u,[D_E,\chi]\phi)_\mu
 =(\chi f+[D_E,\chi]u,\phi)_\mu .
\end{equation}
Extending $\chi u$ and $\chi f+[D_E,\chi]u$ by zero to $V$, we obtain a compactly supported element $\chi u$ of the maximal domain on $V$.
By the relative domain condition it belongs to the minimal domain, hence to $W^{1,2}_0(V;S)$.
Taking $\chi=1$ near any given compact subset of $W$ proves local regularity.

Conversely, take $u\in\operatorname{Dom}D_{\max}(V)$ with compact support $K\subset V$. The weak equation with $f=D_{\max}(V)u$ gives $u\in W^{1,2}_{\mathrm{loc}}(V;S)$ by the assumed regularity. Multiplication by a cutoff equal to one near $K$ then places $u$ in $W^{1,2}_0(V;S)=\operatorname{Dom}D_{\min}(V)$.

For the restriction statement, let $W\subseteq O$ be open and assume the relative domain condition on $O$.
Take $u\in\operatorname{Dom}D_{\max}(W)$ with compact support $K\subset W$.
Testing against compactly supported Lipschitz spinors on $W\setminus K$ shows that $D_{\max}(W)u$ vanishes there.
Choose a real $\chi\in\operatorname{Lip}_c(W)$ equal to one near $K$.
By identity~\eqref{eq:weak-cutoff}, the zero extension $\widetilde u$ belongs to $\operatorname{Dom}D_{\max}(O)$ and $D_{\max}(O)\widetilde u$ is the zero extension of $D_{\max}(W)u$.
By the hypothesis on $O$, there are compactly supported Lipschitz spinors converging to $\widetilde u$ in the graph norm.
Multiplying the approximating spinors by $\chi$ gives compactly supported Lipschitz spinors on $W$.
They still converge in graph norm by the identity $D_E(\chi v)=\chi D_Ev+[D_E,\chi]v$ and boundedness of the commutator, proving the same condition on $W$.
\end{proof}

\section{Detecting branching for maps of bounded length distortion}\label{sec:branching}

To detect branching of a BLD map $F$, we use the Dirichlet eigenfunctions of the Laplacian for the pullback metric on a source ball. Under the relative domain condition for $D_F$, bounds on their iterated derivatives along the $X_i$ give analytic factorizations through $F$ on a smaller ball. The radius is independent of the eigenvalue, so completeness of the eigenfunctions forces $F$ to be injective there.

\subsection{Regularity of solutions to the Laplace eigenvalue equation}\label{subsec:scalar-derivatives}
Let $F:U\to\mathbb R^n$ be an orientation-preserving $L$-BLD map on a Euclidean domain, and fix a ball $B_R=B(p,R)\Subset U$. Write $B_t=B(p,t)$ for $0<t\le R$.
The pullback metric $g=\sum_j\mathrm dF_j\otimes\mathrm dF_j$ has matrix $(DF)^TDF$ in the source coordinates and volume measure $\mathrm d\mu=(\det DF)\,\mathrm dx$.
Since the singular values of $DF$ lie in $[L^{-1},L]$ almost everywhere, $g$ is uniformly elliptic and $L^{-n}\le\det DF\le L^n$.
Let $X_1,\ldots,X_n$ be the frame dual to $\mathrm dF_1,\ldots,\mathrm dF_n$ as in \eqref{eq:2.1}. The metric $g$ determines the sesquilinear form
\[
 \mathcal E(h,v)=\int_{B_R}\sum_j\overline{X_jh}\,X_jv\,\mathrm d\mu,
 \qquad h,v\in W^{1,2}(B_R;\mathbb C).
\]
Its diagonal $\mathcal E(h,h)$ is the Dirichlet energy of $h$. For local Sobolev functions the same pairing is defined whenever one factor has compact support. We write $(h,v)_\mu=\int_{B_R}\bar h v\,\mathrm d\mu$.
In this section, write $\|v\|_{2,B_t}=\|v\|_{L^2(B_t,\mu)}$ for $0<t\le R$ and $\|v\|_2=\|v\|_{2,B_R}$.

\begin{definition}\label{def:dirichlet-eigenfunction}
Fix $\lambda\ge0$. A complex-valued function $h\in W^{1,2}_{\mathrm{loc}}(B_R)$ is a \emph{weak solution} of the Laplace--Beltrami equation $-\Delta_g h=\lambda h$ on $B_R$ if
\begin{equation}\label{eq:weak-laplace}
 \mathcal E(h,\psi)=\lambda(h,\psi)_\mu
 \qquad\text{for every }\psi\in\operatorname{Lip}_c(B_R).
\end{equation}
A nonzero solution $h\in W^{1,2}_0(B_R)$ is a \emph{Dirichlet eigenfunction} of $-\Delta_g$ with eigenvalue $\lambda$.
\end{definition}

In source coordinates, \eqref{eq:weak-laplace} says that
\[
 -\operatorname{div}_x\!\bigl((\det DF)g^{-1}\nabla_x h\bigr)=\lambda(\det DF)h
 \qquad\text{in distributions on }B_R .
\]
The coefficients are real, so the real and imaginary parts of $h$ solve the same equation.

For $s\in\Sigma_n$, regarded as a constant spinor, put $w_s=D_F(hs)=\sum_j(X_jh)c_js$.
When $h$ solves \eqref{eq:weak-laplace}, identity~\eqref{eq:2.7} gives $D_Fw_s=\lambda hs$ weakly on $B_R$.
If $D_F$ satisfies the relative domain condition on a neighborhood of $\overline{B_R}$, Lemma~\ref{lem:interior-regularity} then gives $w_s\in W^{1,2}_{\mathrm{loc}}(B_R;\Sigma_n)$.
Varying $s$ recovers the individual derivatives, and a second application of \eqref{eq:2.7} shows that they solve the same equation as $h$.

\begin{proposition}\label{prop:3.1}
Suppose $D_F$ is essentially self-adjoint relative to the boundary on a neighborhood of $\overline{B_R}$. If $h$ is a weak solution of \eqref{eq:weak-laplace} on $B_R$ with parameter $\lambda\ge0$, then for every $k\ge1$ and $i_1,\ldots,i_k\in\{1,\ldots,n\}$, the iterated derivative $X_{i_1}\cdots X_{i_k}h$ belongs to $W^{1,2}_{\mathrm{loc}}(B_R)$ and satisfies the same weak equation with the same $\lambda$. The iterated derivative $X_{i_1}\cdots X_{i_k}h$ is invariant, up to equality almost everywhere on $B_R$, under permutations of the indices $i_1,\ldots,i_k$.
\end{proposition}

\begin{proof}
Fix $s\in\Sigma_n$ and put $w_s=D_F(hs)$. Since $h\in W^{1,2}_{\mathrm{loc}}(B_R)$, we have $w_s\in L^2_{\mathrm{loc}}(B_R;\Sigma_n)$.
For any compactly supported Lipschitz test spinor $\phi$, the fiber inner product $\langle s,\phi\rangle$ is a scalar-valued test function.
Identities~\eqref{eq:2.7} and \eqref{eq:weak-laplace} give
\[
 (w_s,D_F\phi)_\mu
   =\mathcal E(h,\langle s,\phi\rangle)
   =\lambda(hs,\phi)_\mu .
\]
Thus $D_Fw_s=\lambda hs$ weakly on the whole ball.
The relative domain condition restricts to $B_R$, so Lemma~\ref{lem:interior-regularity} gives $w_s\in W^{1,2}_{\mathrm{loc}}(B_R;\Sigma_n)$.
For any local $W^{1,2}$ spinor $u$, symmetry extends to the identity $(u,D_F\phi)_\mu=(D_Fu,\phi)_\mu$, where $D_Fu$ is computed from weak derivatives.
Indeed, multiply $u$ by a cutoff equal to one near $\operatorname{supp}\phi$ and approximate the product in $W^{1,2}$ by compactly supported smooth spinors.
Boundedness of the coefficients of $D_F$ gives convergence in both pairings.
In particular, the differential expression applied to $w_s$ agrees with $\lambda hs$ almost everywhere.
A second application of \eqref{eq:2.7}, followed by symmetry for $hs$, yields
\[
 \sum_j(X_jw_s,X_j\phi)_\mu
    =(D_Fw_s,D_F\phi)_\mu
    =\lambda(hs,D_F\phi)_\mu
    =\lambda(w_s,\phi)_\mu .
\]
Taking $\phi$ to be a scalar-valued test function times an element of a fixed orthonormal basis of $\Sigma_n$ shows that each component of $w_s$ in that basis solves \eqref{eq:weak-laplace} with the same $\lambda$.

As $s$ ranges over a basis of $\Sigma_n$, the spinors $w_s$ are the columns of the matrix $\sum_j(X_jh)c_j$. For $N=\dim_{\mathbb C}\Sigma_n$, the Clifford relations and cyclicity of the trace give $\operatorname{tr}(c_i^*c_j)=N\delta_{ij}$. Hence
\[
 X_i h=\frac1N\operatorname{tr}\!\left(c_i^*\sum_j(X_jh)c_j\right).
\]
Thus $X_i h$ is a constant linear combination of $W^{1,2}_{\mathrm{loc}}$ solutions of the same equation.
Iteration shows that every ordered derivative lies in $W^{1,2}_{\mathrm{loc}}$ and satisfies the equation with the original $\lambda$.

To compare the orders of differentiation, let $v$ be $h$ or any of its iterated derivatives and write its weak differential as $\mathrm dv=\sum_j(X_jv)\,\mathrm dF_j$.
We have proved that $X_jv\in W^{1,2}_{\mathrm{loc}}(B_R)$.
Since each $\mathrm dF_j$ is Whitney flat and distributionally closed, Lemma~\ref{lem:weak-leibniz} gives
\begin{equation}\label{eq:3.2}
 0=\mathrm d^2v=\sum_j\mathrm d(X_jv)\wedge\mathrm dF_j
\end{equation}
as an identity of $L^2_{\mathrm{loc}}$ two-forms.
Evaluating \eqref{eq:3.2} on $X_a,X_b$ almost everywhere gives $X_aX_bv-X_bX_av=0$.
Since $v$ may itself be an iterated derivative, we may interchange any adjacent pair and apply the preceding derivatives to equal Sobolev functions.
All permutations give the same result.
\end{proof}

For a multi-index $\alpha$, let $h_\alpha=X^\alpha h$ denote this common derivative, with $h_0=h$. If $e_j$ is the $j$th coordinate multi-index, then
\[
 \mathrm dh_\alpha=\sum_j h_{\alpha+e_j}\,\mathrm dF_j .
\]
In \S\ref{subsec:analytic-factorization} we use this identity to differentiate a polynomial in the target variable $z$ with respect to the source variable $y$, keeping $z$ fixed.
We first estimate the coefficient functions $h_\alpha$ on a fixed ball.

\begin{lemma}\label{lem:3.2}
Under the hypotheses of Proposition~\ref{prop:3.1}, assume in addition that $h\in L^2(B_R,\mu)$. There are constants $C=C(n,L)>0$ and $M\ge0$ such that
\begin{equation}\label{eq:3.3}
 \|h_\alpha\|_{L^\infty(B_{R/2})}
       \le M(C/R)^{|\alpha|}\,|\alpha|!
 \qquad\text{for every multi-index $\alpha$.}
\end{equation}
The same $M$ works for all derivative orders and depends only on $n,L,R,\lambda$ and $\|h\|_{L^2(B_R,\mu)}$. Every $h_\alpha$ has a Lipschitz representative on $B_{R/2}$.
\end{lemma}

\begin{proof}
Let $v$ solve \eqref{eq:weak-laplace}. Fix a ball $B\Subset B_R$ and $\psi\in W^{1,2}_0(B;\mathbb C)$. Choose $\psi_m\in C_c^\infty(B;\mathbb C)$ converging to $\psi$ in $W^{1,2}(B)$ and test \eqref{eq:weak-laplace} with their zero extensions to $B_R$. Since $v\in W^{1,2}(B)$ and $(\det DF)g^{-1}$ and $\det DF$ are bounded, both pairings converge. Thus $\mathcal E(v,\widetilde\psi)=\lambda(v,\widetilde\psi)_\mu$ for the zero extension $\widetilde\psi$ of $\psi$.

For $0<s<t\le R$, choose a real Lipschitz cutoff $\eta$ equal to one on $B_s$, zero outside $B_{(s+t)/2}$ and satisfying $0\le\eta\le1$ and $|\nabla_x\eta|\le2/(t-s)$. For $(s+t)/2<r<t$, we have $\eta^2v\in W^{1,2}_0(B_r;\mathbb C)$ and $B_r\Subset B_R$ even when $t=R$. We may therefore test \eqref{eq:weak-laplace} with $\eta^2v$. Write $Xv=(X_1v,\ldots,X_nv)$. Expanding the product, taking real parts and applying Cauchy--Schwarz gives, in the $L^2(\mu)$ norm,
\[
 \|\eta Xv\|_2^2
 \le \lambda\|\eta v\|_2^2+2\|\eta Xv\|_2\,\|v X\eta\|_2 .
\]
Young's inequality absorbs half the left side and gives
\[
 \|\eta Xv\|_2^2
 \le 2\lambda\|\eta v\|_2^2+4\|vX\eta\|_2^2.
\]
Since $|X\eta|\le L|\nabla_x\eta|\le2L/(t-s)$ and $\eta=1$ on $B_s$, we obtain
\[
 \|Xv\|_{2,B_s}^2
 \le\left(2\lambda+\frac{16L^2}{(t-s)^2}\right)\|v\|_{2,B_t}^2.
\]
Taking square roots yields the Caccioppoli estimate
\begin{equation}\label{eq:3.4}
 \|X_jv\|_{2,B_s}
 \le C_0\bigl((t-s)^{-1}+\sqrt\lambda\bigr)\|v\|_{2,B_t},
 \qquad C_0=C_0(n,L).
\end{equation}

For $k=|\alpha|\ge1$, subdivide the interval of radii from $3R/4$ to $R$ into $k$ equal parts.
Apply \eqref{eq:3.4} from the largest ball inward to estimate one further derivative along an $X_j$ at each step.
By Proposition~\ref{prop:3.1} the same $\lambda$ occurs at all $k$ steps, which gives
\begin{align}
 \|h_\alpha\|_{2,B_{3R/4}}
 &\le [C_0(4k/R+\sqrt\lambda)]^k\,\|h\|_{2,B_R}\notag\\
 &\le e^{R\sqrt\lambda/4}(4eC_0/R)^k k!\,\|h\|_{2,B_R}.
 \label{eq:3.5}
\end{align}
In the second inequality we factor out $(4k/R)^k$ and use $(1+R\sqrt\lambda/(4k))^k\le e^{R\sqrt\lambda/4}$ together with $k^k\le e^k k!$.

To pass to the supremum norm, we use a fixed number of further derivatives, independent of $k$. On $B_{R/2}$ put $p_\ell=2n/(n-\ell)$ for $0\le\ell<n$ and $p_n=\infty$. For $\ell<n-1$, choose $q=2n/(n-\ell+1)$. Then $1<q<n$, $q\le p_\ell$, and $1/p_{\ell+1}=1/q-1/n$. On this bounded ball, Hölder's inequality followed by the Sobolev inequality gives $W^{1,p_\ell}\subset W^{1,q}\hookrightarrow L^{p_{\ell+1}}$. The final embedding $W^{1,2n}\hookrightarrow L^\infty$ follows from Morrey's inequality and also covers $n=1$ \cite[\S5.6.1, Theorem~2, and \S5.6.2, Theorem~5]{evans}.

For $v=h_\alpha$ or any further iterated derivative along the $X_j$, the identity $\mathrm dv=\sum_j(X_jv)\,\mathrm dF_j$ bounds the $W^{1,p_\ell}$ norm of $v$ by the $L^{p_\ell}$ norms of $v$ and the derivatives $X_jv$.
The bounds $L^{-n}\le\det DF\le L^n$ allow us to compare these norms in $\mu$ and $\mathrm dx$.
Iterating the embeddings and rescaling from the unit ball gives
\[
 \|h_\alpha\|_{L^\infty(B_{R/2})}
 \le C_1R^{-n/2}\sum_{|\beta|\le n}
       R^{|\beta|}\|h_{\alpha+\beta}\|_{2,B_{R/2}},
 \qquad C_1=C_1(n,L).
\]
Apply \eqref{eq:3.4} at most $n$ times, using radii spaced by $R/(4n)$ between $R/2$ and $3R/4$.
For $|\beta|\le n$, this gives
\[
 R^{|\beta|}\|h_{\alpha+\beta}\|_{2,B_{R/2}}
 \le [C_0(4n+R\sqrt\lambda)]^{|\beta|}
       \|h_\alpha\|_{2,B_{3R/4}}.
\]
After enlarging $C_1$ by a factor depending only on $n,L$, we obtain
\[
 \|h_\alpha\|_{L^\infty(B_{R/2})}
 \le C_1R^{-n/2}(1+R\sqrt\lambda)^n
       \|h_\alpha\|_{2,B_{3R/4}}.
\]
Combining this bound with \eqref{eq:3.5} proves \eqref{eq:3.3} with $C=\max\{1,4eC_0\}$ and
\[
 M=C_1R^{-n/2}(1+R\sqrt\lambda)^n
       e^{R\sqrt\lambda/4}\|h\|_{2,B_R}.
\]
For $\alpha=0$, the same choice of $M$ applies because $\|h\|_{2,B_{3R/4}}\le\|h\|_{2,B_R}$ and $e^{R\sqrt\lambda/4}\ge1$.
Finally, \eqref{eq:3.3} bounds every coefficient $h_{\alpha+e_j}$ of $\mathrm dh_\alpha$, so $h_\alpha\in W^{1,\infty}(B_{R/2})$.
Convexity of the ball gives its Lipschitz representative.
\end{proof}

\subsection{Analytic factorization on a common ball}\label{subsec:analytic-factorization}

By Lemma~\ref{lem:3.2}, each iterated derivative $h_\alpha$ has a Lipschitz representative on $B_{R/2}$.
We can therefore evaluate $h_\alpha$ at every point, including branch points of $F$, and use these values to form power series in the target variable $z$.
To estimate the remainder, we compare the polynomial truncations centered at the images of two source points while holding $z$ fixed.
The radius of the ball on which the factorization holds is independent of the parameter $\lambda$, so the same ball works for all Dirichlet eigenfunctions.

\begin{proposition}\label{prop:4.1}
Under the hypotheses of Lemma~\ref{lem:3.2}, there is $0<r<R/2$, depending only on $R,n,L$, such that every weak solution $h$ in that lemma has the form $h=G_h\circ F$ on $B_r=B(p,r)$. Here $h$ is its Lipschitz representative and $G_h$ is complex-valued and real analytic on a neighborhood of $F(B_r)$.
\end{proposition}

\begin{proof}
Take the Lipschitz representatives of the iterated derivatives $h_\alpha=X^\alpha h$, with $h_0=h$.
For $k\ge1$, define the polynomial in the target variable $z$, centered at $F(y)$, by
\[
 P_{k-1}(y,z)=\sum_{|\alpha|<k}\frac{h_\alpha(y)}{\alpha!}\,(z-F(y))^\alpha,
 \qquad y\in B_{R/2},\quad z\in\mathbb R^n .
\]
For fixed $z$, the function $y\mapsto P_{k-1}(y,z)$ is Lipschitz.
By Proposition~\ref{prop:3.1}, $\mathrm dh_\alpha=\sum_jh_{\alpha+e_j}\,\mathrm dF_j$.
We differentiate weakly with respect to $y$, keeping $z$ fixed.
The derivative of the coefficient $h_\alpha$ in $P_{k-1}$ contributes $\frac{(z-F(y))^\alpha}{\alpha!}\,h_{\alpha+e_j}(y)\,\mathrm dF_j(y)$ for each $j$.
When $|\alpha|<k-1$, differentiating the $j$th coordinate factor of the monomial indexed by $\alpha+e_j$ gives its negative.
Summing the remaining terms of degree $k-1$ gives
\begin{equation}\label{eq:4.1}
 \mathrm d_yP_{k-1}(y,z)
 =\sum_{|\alpha|=k-1}\sum_j
 \frac{(z-F(y))^\alpha}{\alpha!}\,h_{\alpha+e_j}(y)\,\mathrm dF_j(y).
\end{equation}

Let $C=C(n,L)\ge1$ be the constant in \eqref{eq:3.3}, and set
\[
 r=\frac{R}{8\sqrt n\,LC},\qquad
 q=\frac{2\sqrt n\,LCr}{R}=\frac14.
\]
Then $0<r<R/2$.
For $x\in B_r$, fix $z=F(x)$.
The upper length bound on source segments gives $|F(x)-F(y)|_1\le2\sqrt n\,Lr$ on $B_r$, where $|\cdot|_1$ is the sum of the absolute values of the coordinates.
The multinomial identity
\[
 \sum_{|\alpha|=k-1}\frac{|(F(x)-F(y))^\alpha|}{\alpha!}
 =\frac{|F(x)-F(y)|_1^{k-1}}{(k-1)!},
\]
together with $\|\mathrm dF_j\|_{L^\infty}\le L$ and \eqref{eq:3.3}, gives
\[
 \begin{aligned}
 \|\mathrm d_yP_{k-1}(\,\cdot\,,F(x))\|_{L^\infty(B_r)}
 &\le nL\,M(C/R)^k k!\,\frac{(2\sqrt n\,Lr)^{k-1}}{(k-1)!}\\
 &=nL\,M(C/R)\,kq^{k-1}.
 \end{aligned}
\]
On the convex ball $B_r$ the weak gradient bound controls the Lipschitz constant of this representative.
Comparing its values at $p$ and $x$ and using $P_{k-1}(x,F(x))=h(x)$ therefore gives
\[
 |h(x)-P_{k-1}(p,F(x))|\le nL\,M(Cr/R)\,kq^{k-1}.
\]
The constant $M$ may depend on $h$ and $\lambda$, but for each fixed $h$ the remainder tends to zero uniformly in $x$.
The radius $r$ depends only on $R,n,L$, so these factorizations hold on one ball for all Dirichlet eigenfunctions.

At the fixed center $p$, the sum of the absolute values of the degree-$j$ terms is at most $M(C|z-F(p)|_1/R)^j$. Thus the polynomials $P_{k-1}(p,z)$ are the partial sums of a power series defining a real analytic function $G_h$ on $|z-F(p)|_1<R/C$. This set contains $F(B_r)$ since $|F(x)-F(p)|_1\le\sqrt n\,Lr$. The remainder estimate gives $G_h(F(x))=h(x)$ at every $x\in B_r$.
\end{proof}

\subsection{Local injectivity from the Dirichlet eigenfunctions}\label{subsec:local-injectivity}
\begin{proof}[Proof of Theorem~\ref{thm:bld}]
Assume first that $D_F$ is essentially self-adjoint relative to the boundary on a neighborhood of $p$. Choose $B_R=B(p,R)$ with closure inside that neighborhood. To construct a complete family of Dirichlet eigenfunctions as in Definition~\ref{def:dirichlet-eigenfunction}, take the Dirichlet form $\mathcal E$ on $W^{1,2}_0(B_R)\subset L^2(B_R,\mu)$. Uniform ellipticity and the bounds on $\det DF$ make $\mathcal E+(\cdot,\cdot)_\mu$ an inner product with norm equivalent to the $W^{1,2}$ norm in the source coordinates. For each $f\in L^2(B_R,\mu)$ let $Kf\in W^{1,2}_0(B_R)$ be the unique Riesz representative satisfying
\begin{equation}\label{eq:dirichlet-resolvent}
 \mathcal E(Kf,v)+(Kf,v)_\mu=(f,v)_\mu
 \qquad(v\in W^{1,2}_0(B_R)).
\end{equation}
The map $K$ is bounded into the form domain.
The embedding of that domain into $L^2(B_R)$ is compact on a ball \cite[\S5.7, remark following Theorem~1]{evans}, so equivalence of the two $L^2$ norms makes $K$ compact on $L^2(B_R,\mu)$.
For $f_1,f_2\in L^2(B_R,\mu)$, testing \eqref{eq:dirichlet-resolvent} for $f=f_1$ with $v=Kf_2$ and using Hermitian symmetry gives $(f_1,Kf_2)_\mu=(Kf_1,f_2)_\mu$.
For $f_1=f_2=f$, equation~\eqref{eq:dirichlet-resolvent} gives $(f,Kf)_\mu=\mathcal E(Kf,Kf)+\|Kf\|_2^2$.
If $Kf=0$, the same equation and density of the form domain imply $f=0$.
The spectral theorem for compact self-adjoint operators gives an orthonormal basis $h_\nu$ with $Kh_\nu=t_\nu h_\nu$, $t_\nu>0$.
This is the standard construction of the Dirichlet resolvent, as in \cite[\S6.5.1]{evans}, applied to the metric $g$.
Since $h_\nu=t_\nu^{-1}Kh_\nu$, each basis function belongs to $W^{1,2}_0(B_R)$.
Substitution in \eqref{eq:dirichlet-resolvent} gives \eqref{eq:weak-laplace} with $\lambda_\nu=t_\nu^{-1}-1=\mathcal E(h_\nu,h_\nu)/\|h_\nu\|_2^2\ge0$.

By Proposition~\ref{prop:4.1}, every $h_\nu$ factors through $F$ on the same $B_r$. Let $\mu_F=F_*(\mu|_{B_r})$. The pullback
\[
 L^2(\mathbb R^n,\mu_F)\longrightarrow L^2(B_r,\mu),
 \qquad v\longmapsto v\circ F ,
\]
is an isometry by the definition of pushforward and therefore has closed range.
The range contains each $h_\nu|_{B_r}$, since the real analytic function $G_{h_\nu}$ on the open set $F(B_r)$ extends by zero to a Borel function of squared norm $\|h_\nu\|_{2,B_r}^2$.
These restrictions span a dense subspace.
Indeed, extend an arbitrary $L^2$ function on $B_r$ by zero to $B_R$, approximate the extension by finite sums of the $h_\nu$, and restrict to $B_r$.
The pullback is thus surjective.

Suppose two distinct points of $B_r$ have the same image. Choose disjoint open neighborhoods $U_1,U_2\subset B_r$ of these points. Since $F$ is open, $F(U_1)\cap F(U_2)$ contains an open ball $W$ about their common image. For each Borel set $A\subset W$ apply the area formula \cite[3.2.3]{federer} to the Lipschitz map $F$ on $U_j\cap F^{-1}(A)$. Its Jacobian is the density of $\mu$, and every $z\in W$ has a preimage in each $U_j$. Thus for $j=1,2$,
\begin{equation}\label{eq:4.2}
 \bigl(F_*(\mu|_{U_j})\bigr)(A)
 =\int_A\#\bigl(U_j\cap F^{-1}(z)\bigr)\,\mathrm dz \ \ge\ |A|.
\end{equation}
By surjectivity, $\mathbf1_{U_1}=v\circ F$ $\mu$-almost everywhere on $B_r$ for some Borel representative $v$.
On the first neighborhood this equality shows that $\{z\in W:v(z)\ne1\}$ is null for $F_*(\mu|_{U_1})$.
On the second it shows that $\{z\in W:v(z)\ne0\}$ is null for $F_*(\mu|_{U_2})$.
By \eqref{eq:4.2} both sets are Lebesgue null, yet their union is the open ball $W$.
This contradiction proves that $F$ is injective on $B_r$ and hence, by openness, a homeomorphism there onto its image.

Conversely, assume $F$ is a homeomorphism onto its image on a neighborhood of $p$. Choose a source ball $V$ about $p$ inside that neighborhood and a target ball $Q$ about $F(p)$ with $\overline Q\subset F(V)$. On $V$ the upper length bound along segments makes $F$ $L$-Lipschitz. For $y,z\in Q$, the inverse branch $(F|_V)^{-1}$ lifts the segment $[y,z]$ to a path of length at most $L|y-z|$ by the lower BLD inequality \cite[Theorem~2.16]{martio-vaisala}. Thus $F$ restricts to a bi-Lipschitz map from $(F|_V)^{-1}(Q)$ onto $Q$.

Under the standard trivializations of the spinor bundles, the area formula with multiplicity one shows that the pullback
\[
 L^2(Q;\Sigma_n)\longrightarrow L^2((F|_V)^{-1}(Q);\Sigma_n,\mu),
 \qquad v\longmapsto v\circ F,
\]
is unitary.
The pullback and its inverse preserve compactly supported Lipschitz spinors.
The chain rule gives $X_j(v\circ F)=(\partial_jv)\circ F$ almost everywhere.
The pullback therefore intertwines the Euclidean Dirac operator and $D_F$ on their initial domains, and hence also their closures and adjoints.

Let $v$ be compactly supported in $Q$ and in the maximal domain of the Euclidean Dirac operator $D$. By locality, $D_{\max}v$ vanishes off $\operatorname{supp}v$. Testing against a cutoff equal to one near this support shows that the zero extensions satisfy $D\widetilde v=\widetilde{D_{\max}v}$ weakly on $\mathbb R^n$. The right side lies in $L^2$. The Clifford relations give $\bigl|(i\sum_j c_j\xi_j)s\bigr|=|\xi|\,|s|$, so Plancherel's theorem implies $\widetilde v\in W^{1,2}(\mathbb R^n;\Sigma_n)$. Mollification with sufficiently small support approximates $v$ by smooth spinors compactly supported in $Q$, in the Sobolev norm and hence in graph norm. Thus $v$ belongs to the minimal domain on $Q$. Unitary pullback proves the relative domain condition on the chosen inverse image, a neighborhood of $p$.
\end{proof}

\begin{example}\label{ex:4.2}
For an integer $m\ge2$, let $F(r,\theta)=(r,m\theta)$ be the winding map on a disk.
The pulled-back Euclidean metric is $g=\mathrm dr^2+m^2r^2\,\mathrm d\theta^2$, with volume $\mathrm d\mu=mr\,\mathrm dr\,\mathrm d\theta$.
The link is the circle $\mathbb R/2\pi\mathbb Z$ with metric $m^2\,\mathrm d\theta^2$, of length $2\pi m$.
For $r>0$, the positively oriented $g$-orthonormal polar frame is $(\partial_r,(mr)^{-1}\partial_\theta)$.
Relative to the standard Cartesian frame on the target, its image under $DF$ rotates by $m\theta$.
After one circuit its spin lift differs from its initial value by $(-1)^m$.
Thus, in the polar frame, spinors on the link satisfy antiperiodic boundary conditions for odd $m$ and periodic boundary conditions for even $m$.
The spin structure corresponding to antiperiodic boundary conditions is the bounding spin structure, since the normal and tangent frame on the boundary of the Euclidean disk makes one full rotation.
On this link, the two boundary conditions give the Fourier frequencies $(j+1/2)/m$ and $j/m$, respectively, for $j\in\mathbb Z$ \cite[\S3, pp.~20--21]{baer-spin-structure}.
The minimum absolute value of the eigenvalues of the link Dirac operator is therefore $1/(2m)$ for odd $m$ and zero for even $m$.

Here the minimal and maximal domains refer to $D_F$ on the whole source disk, with initial domain the compactly supported Lipschitz spinors in the standard pullback trivialization of Theorem~\ref{thm:bld}.
To construct an element of $\operatorname{Dom}D_{\max}\setminus\operatorname{Dom}D_{\min}$, set $a=1/m$ and $h=r^a\cos\theta$.
Its Euclidean gradient on the punctured source disk is $O(r^{a-1})$, and the Dirichlet energy of $h$ near the origin is finite because $\int_0^\varepsilon r^{2a-1}\,\mathrm dr<\infty$.
Integration by parts for the first derivatives on an annulus gives a boundary term of size $O(\varepsilon^{a+1})$, so $h\in W^{1,2}_{\mathrm{loc}}$ across zero.
For $r>0$, the Laplace--Beltrami operator of $g$ gives $\Delta_g h=(a^2-m^{-2})r^{a-2}\cos\theta=0$.
On the circle $r=\varepsilon$ the normal flux against a bounded Lipschitz test is $O(\varepsilon^a)$, since the boundary length element is $m\varepsilon\,\mathrm d\theta$.
Integration by parts on annuli and passage to $\varepsilon=0$ show that $h$ is weakly harmonic on the disk.
Fix $s\in\Sigma_2$ with $|s|=1$.
By \eqref{eq:2.7}, the spinor $w=D_F(hs)$ satisfies $D_Fw=0$ weakly.
Since $h$ is real, Clifford multiplication gives
\[
 |w|^2=|\partial_rh|^2+(mr)^{-2}|\partial_\theta h|^2
       =a^2r^{2a-2}.
\]
Although $w$ is locally square integrable, the squared radial derivative of $|w|$ has divergent integral at zero, proportional to $\int_0^\varepsilon r^{2a-3}\,\mathrm dr$.
If $w$ were locally $W^{1,2}$ at zero, its norm would be as well.
Choose a real compactly supported Lipschitz cutoff $\chi$ equal to one near zero.
In the weak sense, $D_F(\chi w)=[D_F,\chi]w\in L^2$, so $\chi w$ belongs to the maximal domain.
Since $\chi=1$ near the origin, $\chi w$ fails to be locally $W^{1,2}$ there.
The graph norm estimate~\eqref{eq:2.6} therefore excludes $\chi w$ from the minimal domain.
\end{example}
\section{Stability of the relative domain condition}\label{sec:comparison}

To apply Theorem~\ref{thm:bld} to the flat coframes of Theorem~\ref{thm:local}, we compare a coframe with the differential of its radial map.
Their distance in $L^\infty$ controls the difference between the principal parts of the two Dirac operators on compactly supported Lipschitz spinors.
The graph norm estimate applies on the minimal domain.
If the relative domain condition holds and $u$ belongs to the maximal domain, then $\chi u$ belongs to the minimal domain for every compactly supported Lipschitz cutoff $\chi$. This lets us estimate the perturbation on both entries of the self-adjoint block operator $\mathcal T$ in~\eqref{eq:block-operators}.

\subsection{A perturbation lemma for first-order operators}\label{subsec:block-perturbation}
\begin{lemma}\label{lem:block-perturbation}
Let $B$ be a bounded Euclidean ball, and let $P,Q$ be symmetric first-order differential operators with bounded measurable matrix-valued coefficients on the initial domain $\operatorname{Lip}_c(B;\mathbb C^N)$ in $L^2(B;\mathbb C^N,\mathrm dx)$.
All norms in the following estimates are Lebesgue $L^2$ norms.
Suppose there are constants $K,K_0,\delta,b\ge0$ with $K\delta<1$ such that, for every $v$ in this domain,
\begin{equation}\label{eq:perturbation-bounds}
 \|\nabla_x v\|_2\le K\|Pv\|_2+K_0\|v\|_2,\qquad
 \|(Q-P)v\|_2\le\delta\|\nabla_x v\|_2+b\|v\|_2 .
\end{equation}
If $P$ is essentially self-adjoint relative to the boundary on $B$, then $Q$ is essentially self-adjoint relative to the boundary on every ball $B'\Subset B$.
\end{lemma}

\begin{proof}
Work in $\mathcal{H}=L^2(B;\mathbb C^N,\mathrm dx)$ and set $T=P_{\min}(B)$, so that $T^*=P_{\max}(B)$.
By the first bound in \eqref{eq:perturbation-bounds} and the boundedness of the coefficients of $P$, the graph norm on the core is equivalent to the $W^{1,2}$ norm.
Completing the core gives $\operatorname{Dom}T=W^{1,2}_0(B;\mathbb C^N)$, and density extends both estimates in \eqref{eq:perturbation-bounds} to this domain.

Fix $B'\Subset B$ and choose a real cutoff $\chi\in C^\infty_c(B)$ with $0\le\chi\le1$ and $\chi=1$ near $\overline{B'}$.
The commutator $[P,\chi]$ is a bounded multiplier, skew-adjoint by symmetry of $P$ on the core.
For $u\in\operatorname{Dom}T^*$, testing the adjoint identity against $\chi\varphi$ gives $T^*(\chi u)=\chi T^*u+[P,\chi]u$.
Since $\chi u$ has compact support, the relative domain condition for $P$ implies that $\chi u$ belongs to $\operatorname{Dom}T$.
We may therefore set
\[
 Ru=\chi(Q-P)(\chi u),\qquad u\in\operatorname{Dom}T^*,
\]
where the derivatives of $\chi u$ are its weak derivatives.
Applying \eqref{eq:perturbation-bounds} to $\chi u$ and using the commutator formula, we obtain
\[
 \begin{aligned}
 \|Ru\|_2
 &\le\delta\|\nabla_x(\chi u)\|_2+b\|\chi u\|_2\\
 &\le K\delta\|T(\chi u)\|_2+(\delta K_0+b)\|\chi u\|_2\\
 &\le K\delta\|T^*u\|_2
       +\bigl(b+\delta K_0+K\delta\|[P,\chi]\|\bigr)\|u\|_2,
 \end{aligned}
\]
since multiplication by $\chi$ is a contraction.
Thus
\begin{equation}\label{eq:block-relative}
 \|Ru\|_2\le a\|T^*u\|_2+b_\chi\|u\|_2,\qquad
 a=K\delta<1,\quad b_\chi=b+\delta K_0+a\|[P,\chi]\| .
\end{equation}
The derivatives of the cutoff enter only in $b_\chi$.
If $u,v\in\operatorname{Dom}T^*$, then $\chi u$ and $\chi v$ both belong to $W^{1,2}_0(B)$.
Sobolev approximation extends the symmetry identity for $Q-P$ to this space, so $(Ru,v)=((Q-P)(\chi u),\chi v)=(u,Rv)$.

On $\operatorname{Dom}T\oplus\operatorname{Dom}T^*\subset \mathcal{H}\oplus\mathcal{H}$, set
\begin{equation}\label{eq:block-operators}
 \mathcal T=\begin{pmatrix}0&T^*\\ T&0\end{pmatrix},
 \qquad
 \mathcal R=\begin{pmatrix}0&R\\ R|_{\operatorname{Dom}T}&0\end{pmatrix}.
\end{equation}
Testing the adjoint of $\mathcal T$ on the two summands separately proves self-adjointness, since $T^{**}=T$.
Symmetry of $T$ implies that $T^*$ agrees with $T$ on $\operatorname{Dom}T$.
Applying \eqref{eq:block-relative} to both entries of $\mathcal R$ gives $\|\mathcal Rz\|\le a\|\mathcal Tz\|+b_\chi\|z\|$ by the triangle inequality in $\mathbb R^2$.
Since $R$ is symmetric, the block $\mathcal R$ is symmetric on this domain.

By the Kato--Rellich theorem, $\mathcal T+\mathcal R$ is self-adjoint on $\operatorname{Dom}T\oplus\operatorname{Dom}T^*$ \cite[Theorem~6.4]{teschl}.
For $\tau$ large enough that $a+b_\chi/\tau<1$, the spectral theorem and the relative bound give $\|\mathcal R(\mathcal T\pm i\tau)^{-1}\|\le a+b_\chi/\tau<1$.
Hence the first factor in
\[
 \mathcal T+\mathcal R\pm i\tau
 =\bigl(I+\mathcal R(\mathcal T\pm i\tau)^{-1}\bigr)
      (\mathcal T\pm i\tau)
\]
has a Neumann-series inverse, as used again in \S\ref{subsec:weighted-comparison}.

Denote the lower left entry by $T_\chi=T+R|_{\operatorname{Dom}T}$.
Its adjoint is the upper right entry of the adjoint block, so self-adjointness gives
\begin{equation}\label{eq:block-adjoint}
 T_\chi^*=T^*+R,\qquad \operatorname{Dom}T_\chi^*=\operatorname{Dom}T^* .
\end{equation}
On $\operatorname{Dom}T$, the two graph bounds from \eqref{eq:block-relative} are $(1-a)\|Tv\|\le\|T_\chi v\|+b_\chi\|v\|$ and $\|T_\chi v\|\le(1+a)\|Tv\|+b_\chi\|v\|$.
Thus $T_\chi$ and $T$ have equivalent graph norms, and $\operatorname{Lip}_c(B;\mathbb C^N)$ is also a core for $T_\chi$.

Let $w\in\operatorname{Dom}Q_{\max}(B')$ have compact support in $B'$ and put $f=Q_{\max}(B')w$.
Testing against compactly supported Lipschitz $\mathbb C^N$-valued functions on $B'\setminus\operatorname{supp}w$ shows that $f$ vanishes there.
Extend $w$ and $f$ by zero to $B$, denoting the extensions by $\widetilde w,\widetilde f$, and choose $\theta\in C_c^\infty(B')$ equal to one near $\operatorname{supp}w$.
On $B'$, where $\chi$ is identically one, we have $T_\chi\varphi=Q\varphi$ for each test function $\varphi\in\operatorname{Lip}_c(B;\mathbb C^N)$.
It follows that
\[
 (\widetilde w,T_\chi\varphi)_B
 =(w,Q(\theta\varphi))_{B'}=(f,\theta\varphi)_{B'}
 =(\widetilde f,\varphi)_B .
\]
Since $\operatorname{Lip}_c(B;\mathbb C^N)$ is a core for $T_\chi$, the identity extends to $\operatorname{Dom}T_\chi$.
By \eqref{eq:block-adjoint}, $\widetilde w$ belongs to $\operatorname{Dom}T^*$, so the relative domain condition for $P$ gives $\widetilde w=\chi\widetilde w\in\operatorname{Dom}T=W^{1,2}_0(B)$.
Since its support is compact in $B'$, mollification inside $B'$ approximates $w$ in $W^{1,2}$ by smooth compactly supported $\mathbb C^N$-valued functions.
The coefficients of $Q$ are bounded, so the same approximants converge in graph norm and $w\in\operatorname{Dom}Q_{\min}(B')$.
\end{proof}

\subsection{Comparing nearby coframes}\label{subsec:nearby-coframes}
The Dirac operators associated with two coframes may act on $L^2$ spaces defined with respect to different volume measures.
In a local spin frame, let $D$ be the Dirac operator of a coframe with coefficient matrix $H$, and set $P=(\det H)D$.
On a ball $B$ where $\det H,(\det H)^{-1}\in L^\infty$, the spaces $L^2(B;\Sigma_n,(\det H)\,\mathrm dx)$ and $L^2(B;\Sigma_n,\mathrm dx)$ consist of the same spinor fields.
The operator $P$ is symmetric in $L^2(B;\Sigma_n,\mathrm dx)$ because $(u,Pv)_{\mathrm dx}=(u,Dv)_{(\det H)\,\mathrm dx}$ on the common initial domain $\operatorname{Lip}_c(B;\Sigma_n)$.
Since the two graph norms are equivalent on this domain, the minimal domains agree and $P_{\min}u=(\det H)D_{\min}u$.
For the maximal domains we use the adjoint identity
\begin{equation}\label{eq:change-density}
 (u,D\varphi)_{(\det H)\,\mathrm dx}=(f,\varphi)_{(\det H)\,\mathrm dx}
 \quad\Longleftrightarrow\quad
 (u,P\varphi)_{\mathrm dx}=((\det H)f,\varphi)_{\mathrm dx}.
\end{equation}
Testing this identity on all compactly supported Lipschitz spinors identifies the maximal domains, with $P_{\max}u=(\det H)D_{\max}u$.
Compact supports are the same in the two spaces, so their relative domain conditions agree.
The only operations on the density used here are multiplication by the bounded functions $\det H$ and $(\det H)^{-1}$.

\begin{proposition}\label{prop:coframe-comparison}
Let $H_0,H_1$ be the matrices of two positively oriented flat coframes on a coordinate ball, and suppose $\|H_k\|_{L^\infty},\|H_k^{-1}\|_{L^\infty}\le L$ for $k=0,1$. There is $\eta=\eta(n,L)>0$ such that, if $\|H_1-H_0\|_{L^\infty}<\eta$, their Dirac operators satisfy the relative domain condition near precisely the same points of the ball.
In particular, if $F$ is a BLD map from a neighborhood of $p$ in the coordinate ball to $\mathbb R^n$ and satisfies
\begin{equation}\label{eq:local-coframe-comparison}
 \|H_0-DF\|_{L^\infty(B(p,r))}\longrightarrow0
 \qquad (r\downarrow0),
\end{equation}
then this condition holds near $p$ for the Dirac operator associated with the coframe with matrix $H_0$ if and only if it holds there for the Dirac operator of $\mathrm dF$.
\end{proposition}

\begin{proof}
In the spin frame of each coframe the spinors take values in $\Sigma_n$.
Denote the two Dirac operators in their respective spin frames by $D_k$ and set $P_k=(\det H_k)D_k$.
By \eqref{eq:2.1} and \eqref{eq:2.4} the first-order part of $P_k$ is
\[
 \sum_{a,i}(\operatorname{adj}H_k)_{ai}\,c_i\,\partial_a,
 \qquad \operatorname{adj}H_k=(\det H_k)H_k^{-1}.
\]
The Clifford matrices $c_i$ are the same in the two frames.
For $n\ge2$, multilinearity of the $(n-1)$st exterior power gives, almost everywhere,
\[
 \|\operatorname{adj}H_1-\operatorname{adj}H_0\|_{\mathrm{op}}
 \le(n-1)L^{n-2}\|H_1-H_0\|_{\mathrm{op}}.
\]
For $n=1$, the adjugate is identically one.
Applying the Clifford norm identity to each row and then Cauchy--Schwarz gives
\[
 \left|\sum_{a,i}(\operatorname{adj}H_1-\operatorname{adj}H_0)_{ai}c_i\partial_a v\right|
 \le\sqrt n\,\|\operatorname{adj}H_1-\operatorname{adj}H_0\|_{\mathrm{op}}|\nabla_x v|.
\]
Equations \eqref{eq:2.3} and \eqref{eq:2.4} bound the lower-order coefficients on relatively compact subballs.
On each such subball it follows that
\[
 \|(P_1-P_0)v\|_2
 \le C(n,L)\|H_1-H_0\|_{L^\infty}\|\nabla_x v\|_2+b\|v\|_2
\]
for all compactly supported Lipschitz spinors $v$ on the subball, with $b$ finite there.

For each $k$, the coefficient $C(n,L)$ of $\|D_kv\|_{L^2((\det H_k)\,\mathrm dx)}$ in \eqref{eq:2.6} depends only on $n,L$.
Since $L^{-n}\le\det H_k\le L^n$, we have
\[
 \|D_kv\|_{L^2((\det H_k)\,\mathrm dx)}
 =\|(\det H_k)^{-1/2}P_kv\|_2
 \le L^{n/2}\|P_kv\|_2.
\]
The first estimate in \eqref{eq:perturbation-bounds} therefore holds for $P_k$ in Lebesgue measure with a common constant $K=K(n,L)$ multiplying $\|P_kv\|_2$.
The bounds on the exterior derivatives enter only in $K_0$ and $b$, which need only be finite.
With $K,C(n,L)\ge1$, take $\eta=(2KC(n,L))^{-1}$.
Then $K\delta$ in Lemma~\ref{lem:block-perturbation} is less than $1/2$ for either ordering of $P_0,P_1$.

Suppose one of the two Dirac operators satisfies the relative domain condition near $p$.
By Lemma~\ref{lem:interior-regularity} we may restrict to a ball about $p$ compactly contained in the given neighborhood and chart.
The corresponding operator $P_k$ satisfies the condition there by \eqref{eq:change-density}.
Lemma~\ref{lem:block-perturbation} gives the condition for $P_{1-k}$ on a smaller ball about $p$, and \eqref{eq:change-density} transfers it to $D_{1-k}$.
Interchanging the two coframes proves the converse.

Under \eqref{eq:local-coframe-comparison} we have $\|DF-H_0\|_{L^\infty}<1/(2L)$ on sufficiently small balls about $p$.
In particular $\|H_0^{-1}(DF-H_0)\|_{L^\infty}<1/2$, so every matrix on the line segment from $H_0$ to $DF$ is invertible almost everywhere and has the same orientation.
We therefore have $\|DF\|_{L^\infty},\|(DF)^{-1}\|_{L^\infty}\le 2L$.
On a smaller ball the coframe difference is less than $\eta(n,2L)$, and the equivalence just proved applies to $\mathrm dF$ at $p$.
\end{proof}

\section{From local degree to a compatible smoothing}\label{sec:degree-smoothability}
Radial integration defines a local degree independent of the choice of compatibly oriented chart and frame.
Proposition~\ref{prop:coframe-comparison} and Theorem~\ref{thm:bld} identify local degree one with the interior $W^{1,2}$ regularity property of Definition~\ref{def:interior-regularity}.
On a closed manifold, degree one everywhere allows us to modify the radial maps so that their local restrictions form a smooth atlas compatible with the given Lipschitz structure.
Their differentials define local bundle maps, which we combine by a partition of unity to obtain the comparison map $b:E\to T^*M_\sigma$ used in \S\ref{sec:spinclass}.
For the global Dirac operator on a closed manifold with a spin structure on $E$, a partition of unity and extension by zero relate the local degree criterion to the domain statements in Corollaries~\ref{cor:global} and~\ref{cor:domain-defects}.

\subsection{The local degree of a cotangent structure}\label{subsec:radial-degree}
\begin{lemma}\label{lem:radial-degree}
Let $\rho=(\rho_1,\ldots,\rho_n)$ be a positively oriented flat coframe on a convex coordinate ball, with coframe matrix $H$ and $H,H^{-1}\in L^\infty_{\mathrm{loc}}$.
For an interior point $p$ define
\begin{equation}\label{eq:radial-coframe-map}
 F_p(x)=\left(\int_{[p,x]}\rho_i\right)_{i=1}^{n}.
\end{equation}
For every $r>0$ such that $B(p,r)$ is compactly contained in the coordinate ball, one has
\begin{equation}\label{eq:radial-approximation}
 \|DF_p-H\|_{L^\infty(B(p,r))}\le C_n r\max_i\|\mathrm d\rho_i\|_{L^\infty(B(p,r))}.
\end{equation}
There exists $r_0>0$ sufficiently small such that $F_p$ is BLD on $B(p,r_0)$ and $i(F_p,q)=i(F_q,q)$ for every $q\in B(p,r_0)$.
The positive local index $i(F_p,p)$ is unchanged under orientation-preserving bi-Lipschitz coordinate changes and replacement of $\rho$ by $R\rho$, where $R$ is a Lipschitz map into $\mathrm{GL}^{+}(n,\mathbb R)$.
For arbitrary orientation choices, the absolute value of the local degree is unchanged.
\end{lemma}

\begin{proof}
Each integral in \eqref{eq:radial-coframe-map} evaluates a flat cochain on an oriented segment.
We use Stokes' formula and the mass bound $|\int_T\omega|\le\|\omega\|_{L^\infty}\operatorname{mass}(T)$, where $\|\omega\|_{L^\infty}$ is the essential supremum of the pointwise comass on a neighborhood of the chain \cite[\S3.1]{heinonen-keith}.
This bound applies to individual Lipschitz arcs without choosing pointwise representatives of the measurable coefficients.
To see this, first integrate on almost every small translate of a Lipschitz chain.
The prism swept out by a translation of length $t$ gives the flat norm bound $t(\operatorname{mass}(T)+\operatorname{mass}(\partial T))$ for the difference of the two chains.
Continuity of the cochain gives the same mass bound on $T$.

For $q,x\in B(p,r)$, Stokes' formula on the oriented triangle $[p,q,x]$ gives
\begin{equation}\label{eq:radial-triangle}
 \big|F_p(x)-F_p(q)-F_q(x)\big|
 \le C_n\max_i\|\mathrm d\rho_i\|_{L^\infty(B(p,r))}
                |p-q|\,|x-q|.
\end{equation}
Before taking norms, the difference on the left is $-\int_{[p,q,x]}\mathrm d\rho$, and the area of the triangle is at most $|p-q|\,|x-q|/2$.
Together with the mass bound on $[q,x]$, this inequality shows that $F_p$ is locally Lipschitz.
On almost every line parallel to a coordinate axis, integration of $\rho$ along a segment agrees with integration of the corresponding column of $H$.
Taking difference quotients on these lines in \eqref{eq:radial-triangle} proves \eqref{eq:radial-approximation}.
See also \cite[Theorem~4.2 and \S4.6]{heinonen-sullivan} and \cite[(3.5)--(3.7)]{heinonen-keith}.

We next use \eqref{eq:radial-approximation} to prove that $F_p$ is BLD on a smaller ball and to obtain the lower bound needed for the comparisons of local degrees.
Choose $r$ so that the right side of \eqref{eq:radial-approximation} is less than half a positive essential lower bound for the least singular value of $H$.
Then every matrix on the segment from $H$ to $DF_p$ is invertible almost everywhere.
In particular, $DF_p$ has positive determinant and its singular values are bounded above and away from zero.
For $n\ge2$, the local Lipschitz regularity of $F_p$, these differential bounds, and the positivity of $\det DF_p$ imply that $F_p$ is $L$-BLD, with $L$ depending only on these bounds \cite[\S2.1 and Theorem~2.16]{martio-vaisala}.
For $n=1$, $H$ is a positive scalar function and
\[
 F_p(x)=\int_p^x H(t)\,\mathrm dt.
\]
Integrating the bounds $0<m\le H\le M<\infty$, valid almost everywhere on the chosen interval, gives
\[
 m|x-y|\le |F_p(x)-F_p(y)|\le M|x-y|
 \qquad(x,y\in B(p,r)).
\]
Thus $F_p$ is orientation-preserving and bi-Lipschitz, hence BLD, with $DF_p=H$ almost everywhere.
In either case, fix a BLD constant $L\ge1$ controlled by these bounds and retain it when shrinking the ball further.

For the comparisons of local degrees, we will use the estimate
\[
 |F_p(x)-F_p(q)|\ge L^{-1}|x-q|
 \qquad\text{for all $x$ sufficiently near $q$}.
\]
Here $q$ is any point of $B(p,r)$; the constant $L$ is fixed, while the neighborhood may depend on $q$.
For $n=1$, the two-sided estimate for $F_p$ gives the required lower bound.
For $n\ge2$, choose a relatively compact connected normal neighborhood $U\subset B(p,r)$ of $q$ for $F_p$: its restriction to $U$ is proper onto a ball centered at $F_p(q)$, and $F_p^{-1}(F_p(q))\cap U=\{q\}$ \cite[\S2.9]{martio-vaisala}.
For $x\in U$, the segment from $F_p(x)$ to $F_p(q)$ has a lift $\beta$ in $U$ from $x$ to $q$ \cite[Corollary~2.11]{martio-vaisala}.
The BLD length inequality gives
\[
 |x-q|\le\ell(\beta)\le L\,\ell(F_p\circ\beta)
       =L|F_p(x)-F_p(q)|,
\]
proving the required bound.

We use this lower bound to compare the local degrees under changes of chart and coframe.
Consider a change of chart $y=\psi(x)$ and suppose the new coframe pulls back to $R(x)\rho$, where $R$ is Lipschitz and invertible.
Let $G_{\psi(p)}$ denote the new radial map in the $y$-chart.
The inverse image $\alpha$ of the segment $[\psi(p),\psi(x)]$ has length at most $C|x-p|$ and lies in $B(p,C|x-p|)$ in the common chart.
Evaluation of the new coframe on the segment $[\psi(p),\psi(x)]$ agrees, componentwise, with evaluation of its pullback $R\rho$ on $\alpha$.
Thus $G_{\psi(p)}(\psi(x))=\int_\alpha R\rho$.
The mass bound and the Lipschitz continuity of $R$ show that replacing it by $R(p)$ changes the integral by $O(|x-p|^2)$.
The cycle $\alpha-[p,x]$ bounds its straight cone to $p$, of area $O(|x-p|^2)$.
Stokes' formula gives
\[
 G_{\psi(p)}(\psi(x))=R(p)F_p(x)+O(|x-p|^2).
\]
On a sufficiently small sphere about $p$, the norm of $R(p)F_p(x)$ is at least $|x-p|/(L\|R(p)^{-1}\|)$.
The straight homotopy from $R(p)F_p$ to $G_{\psi(p)}\circ\psi$ thus misses zero on the sphere.
Writing $\operatorname{or}(\psi)$ for the orientation sign of the chart change, invariance and multiplicativity of local degree give
\[
 \operatorname{or}(\psi)\deg_{\psi(p)}G_{\psi(p)}
   =\operatorname{sgn}\det R(p)\,\deg_p F_p .
\]
This also covers orientation reversal in dimension one.

To compare the indices at nearby points, shrink $r$ so that $C_n r\max_i\|\mathrm d\rho_i\|_{L^\infty(B(p,r))}<1/L$.
Since $|p-q|<r$, equation~\eqref{eq:radial-triangle} then bounds the difference between $F_p-F_p(q)$ and $F_q$ by a constant less than $1/L$ times $|x-q|$, for every $q\in B(p,r)$.
The lower bound $|F_p(x)-F_p(q)|\ge L^{-1}|x-q|$ then keeps the straight homotopy from $F_p-F_p(q)$ to $F_q$ away from zero on all sufficiently small spheres about $q$.
Thus $i(F_p,q)=i(F_q,q)$; for a coframe of $(E,\gamma)$, frame independence gives
\begin{equation}\label{eq:radial-recentering}
 i(F_p,q)=i(F_q,q)=i(E,\gamma,q)\qquad(q\in B(p,r)).
\end{equation}
The choice of $r$ depends only on the bounds for the coframe and its inverse, the bound for $\mathrm d\rho$, and containment in the chart.
The radii of the spheres used in the homotopy may depend on $q$.
\end{proof}

\begin{proof}[Proof of Theorem~\ref{thm:local}]
Choose an oriented Lipschitz orthonormal frame of $E$ on a ball about $p$, lift it to the local spin structure, and write $H$ for its coframe matrix.
Lemma~\ref{lem:interior-regularity} gives the equivalence of conditions (1) and (2), including the restriction to every open subset of a sufficiently small neighborhood of $p$.
By Lemma~\ref{lem:radial-degree}, $F_p$ is BLD near $p$, and \eqref{eq:radial-approximation} shows that $\|DF_p-H\|_{L^\infty(B(p,r))}$ tends to zero as $r\downarrow0$.
Proposition~\ref{prop:coframe-comparison} therefore identifies the relative domain condition for the original coframe near $p$ with the same condition for the Dirac operator of $\mathrm dF_p$ in the standard trivialization of the pullback Euclidean spinor bundle.
By Theorem~\ref{thm:bld}, this condition holds if and only if $F_p$ is a local homeomorphism at $p$.

For an orientation-preserving discrete open map on a normal neighborhood of $p$ whose image is a ball centered at $F_p(p)$, the sum of the positive local indices in each fiber equals the degree at $p$ \cite[\S2.9]{martio-vaisala}.
If that degree is one, every fiber is a singleton, and openness gives a continuous inverse.
Conversely, an orientation-preserving local homeomorphism has degree one.
The one-dimensional primitive has this property directly.
This proves the equivalence with condition (3).
By Lemma~\ref{lem:radial-degree}, the index is the same for any oriented Lipschitz frame, including one orthonormal for another inner product.
Each local spin structure admits the frame lift used above after shrinking the ball.
\end{proof}

For a cotangent structure in Sullivan's sense, a map defining its local degree is obtained by integrating the coframe associated with a local Lipschitz frame along arcs from $p$.
Sullivan explicitly allows these arcs to be the inverse images of straight segments in a Lipschitz coordinate chart \cite[construction preceding Theorem~1, p.~330, and definition of local degree, p.~331]{sullivan1995}.
For the same chart and frame, this map is $F_p$ in \eqref{eq:radial-coframe-map}, so $i(F_p,p)$ is Sullivan's local degree.

\subsection{Smooth approximation of cotangent structures}\label{subsec:smooth-approximation}

Under the degree-one hypothesis, the radial maps of \S\ref{subsec:radial-degree} provide locally bi-Lipschitz coordinates whose differentials approximate the given coframes.
We modify these maps over finitely many families to make their transitions smooth, then combine their differentials into the comparison map.

\begin{proposition}\label{prop:degree-one-approximation}
Let $(E,\gamma)$ be an oriented cotangent structure in the sense of Heinonen and Keith on a closed oriented Lipschitz manifold. If its local degree is one everywhere, then for every $\varepsilon>0$ there are a compatible smoothing $\sigma$ and an oriented Lipschitz bundle isomorphism $b:E\to T^*M_\sigma$ such that
\[
 \|\gamma_\sigma\circ b-\gamma\|_{L^\infty}<\varepsilon.
\]
Here $\gamma_\sigma$ and the background norms are those of Corollary~\ref{cor:smoothing}.
\end{proposition}

We first smooth a map on its overlap with an existing atlas, controlling the correction up to the boundary of the overlap.

\begin{lemma}\label{lem:relative-smooth-approximation}
Let $U\subset\mathbb R^n$ be a bounded convex ball, let $V\subset U$ be open, and let $g$ be a measurable Riemannian metric on $U$ such that
\[
 \Lambda^{-1}|v|\le |v|_g\le\Lambda|v|
 \quad\text{almost everywhere},\qquad \Lambda\ge1.
\]
Write $\|\cdot\|_{L^\infty,g}$ for the $L^\infty$ operator norm with $g$ on the source and the Euclidean metric on the target.
Suppose that $V$ carries a smooth atlas compatible with its Euclidean Lipschitz structure, and let $Y:U\to\mathbb R^n$ be Lipschitz.
Assume that $V$ is covered by smooth coordinate charts $Z_\alpha:W_\alpha\to Q_\alpha$ with convex images such that, for some $\eta\ge0$ and constant matrices $A_\alpha$,
\[
 \|\mathrm dZ_\alpha\|_{L^\infty,g}\le2,
 \qquad
 \|D(Y\circ Z_\alpha^{-1})-A_\alpha\|_{L^\infty(Q_\alpha)}\le\eta.
\]
For every $\delta>0$ there is a Lipschitz map $u:U\to\mathbb R^n$, equal to zero on $U\setminus V$, such that $Y+u$ is smooth in the given atlas on $V$ and
\[
 \begin{aligned}
 |u(x)|&\le\delta\min\{1,\operatorname{dist}(x,\mathbb R^n\setminus V)\},\qquad x\in U,\\
 \|\mathrm du\|_{L^\infty,g}&\le4\eta+\delta,
 \qquad \operatorname{Lip}(u)\le\Lambda(4\eta+\delta).
 \end{aligned}
\]
The Lipschitz constant is measured in the original Euclidean coordinates.
\end{lemma}

\begin{proof}
If $V$ is empty, take $u=0$.
On a chart $Z_\alpha$, put $f=Y\circ Z_\alpha^{-1}$ and mollify $f$ on smaller coordinate balls with a nonnegative smooth kernel of integral one.
The derivative of the mollification $f_\tau$ is an average of derivatives of $f$, so
\[
 \|Df_\tau-A_\alpha\|_{L^\infty}\le\eta,
 \qquad \|Df_\tau-Df\|_{L^\infty}\le2\eta.
\]
The maps $G=f_\tau\circ Z_\alpha$ are smooth in the given atlas and converge uniformly to $Y$ on compact subsets as $\tau\downarrow0$.
The chain rule and the bound for $\mathrm dZ_\alpha$ give
\[
 \|\mathrm dG-\mathrm dY\|_{L^\infty,g}\le4\eta.
\]

Choose a countable locally finite smooth partition of unity $(\chi_\ell)_{\ell\ge1}$ on $V$ whose supports $K_\ell$ are compactly contained in such chart patches.
Put $d_\ell=\operatorname{dist}(K_\ell,\mathbb R^n\setminus V)>0$.
Each $\chi_\ell$ is locally Lipschitz in the original coordinates, and its differential has bounded $g$-norm on its support.
Choose the mollification defining $G_\ell$ so that
\[
 |G_\ell-Y|\le
 \frac{2^{-\ell}\delta\min(1,d_\ell)}{1+\|\mathrm d\chi_\ell\|_{L^\infty,g}}
 \quad\text{on }K_\ell.
\]
Define $u=\sum_\ell\chi_\ell(G_\ell-Y)$ on $V$ and $u=0$ on $U\setminus V$, extending each summand by zero outside its chart patch.
Then $Y+u=\sum_\ell\chi_\ell G_\ell$ is smooth on $V$.
The value estimate in the statement follows from $d_\ell\le\operatorname{dist}(x,\mathbb R^n\setminus V)$ for $x\in K_\ell$.
On $V$, the product rule gives
\[
 \mathrm du
 =\sum_\ell\chi_\ell(\mathrm dG_\ell-\mathrm dY)
   +\sum_\ell(G_\ell-Y)\,\mathrm d\chi_\ell.
\]
The first sum has $g$-norm at most $4\eta$ and the second at most $\delta$.

On balls compactly contained in $V$, this weak gradient bound and the $W^{1,\infty}$ estimate give the Euclidean Lipschitz bound $\Lambda(4\eta+\delta)$ for $u$.
The value estimate makes its zero extension continuous across the boundary of $V$.
Along each connected component of a segment's intersection with $V$, the local Lipschitz bound extends to the endpoints by continuity.
For points in different components, or with one point outside $V$, compare with the intervening boundary points, where $u$ vanishes, and add the bounds.
Convexity of $U$ therefore gives the asserted Lipschitz bound on all of $U$.
Each scalar component of this Lipschitz map has weak derivative zero almost everywhere on its zero set.
Hence $\mathrm du=0$ almost everywhere on $U\setminus V$, and the differential bound also holds on all of $U$.
\end{proof}

\begin{lemma}\label{lem:adjoining-local-coordinates}
Let $O$ be an open subset of an oriented Lipschitz $n$-manifold, equipped with a compatible smooth atlas inducing the given orientation.
Let $U$ be a coordinate ball in the original Lipschitz atlas.
Suppose that $Y:U\to\mathbb R^n$ is orientation-preserving and locally bi-Lipschitz, and that every point of $U$ admits a restriction of $Y$ whose inverse is $L$-Lipschitz in the original coordinates, for a fixed $L\ge1$.
Let $u:U\to\mathbb R^n$ be Lipschitz in these coordinates, with $L\operatorname{Lip}(u)<1$.
If $Z=Y+u$ is smooth on $U\cap O$ in the existing atlas, then $Z$ is orientation-preserving and locally bi-Lipschitz.
Its local restrictions, together with the existing charts on $O$, define a compatible oriented smooth atlas on $O\cup U$.
\end{lemma}

\begin{proof}
Choose an inverse branch of $Y$ over a sufficiently small convex target ball.
On this ball, $Z\circ Y^{-1}=\operatorname{Id}+u\circ Y^{-1}$, so
\[
 \begin{aligned}
 (1-L\operatorname{Lip}(u))|y-z|
 &\le |(Z\circ Y^{-1})(y)-(Z\circ Y^{-1})(z)|\\
 &\le(1+L\operatorname{Lip}(u))|y-z|.
 \end{aligned}
\]
These estimates and invariance of domain show that $Z$ is locally bi-Lipschitz onto open images.
The lower bound persists when $u$ is replaced by $tu$, $0\le t\le1$, so homotopy invariance of local degree preserves the orientation of $Y$.
In an old smooth chart on $U\cap O$, the map $Z$ is smooth and locally bi-Lipschitz.
Its lower Lipschitz bound passes to directional derivatives at every point, making the derivative invertible.
The inverse function theorem gives smooth inverse transitions.
Transitions between restrictions of the same map $Z$ are the identity, so these charts extend the given atlas.
Their local bi-Lipschitz property gives compatibility with the original Lipschitz structure.
\end{proof}

The bundle comparison is obtained by averaging local maps that approximate the same cotangent structure.

\begin{lemma}\label{lem:averaging-cotangent-comparisons}
Fix an oriented cotangent structure $(E,\gamma)$ on a closed oriented Lipschitz manifold $M$, with the background norms of Corollary~\ref{cor:smoothing}.
There is a number $\delta_0>0$, depending only on these data, with the following property.
Let $\sigma$ be a compatible smoothing with the orientation induced from $M$, and let $\{U_i\}$ be a finite open cover of $M$.
Suppose there are locally Lipschitz bundle maps $b_i:E|_{U_i}\to T^*M_\sigma|_{U_i}$ and a number $0\le\delta<\delta_0$ such that
\[
 \|\gamma_\sigma b_i-\gamma\|_{L^\infty(U_i)}\le\delta
 \quad\text{for every }i.
\]
For any nonnegative Lipschitz partition of unity $\lambda_i$ with $\operatorname{supp}\lambda_i\Subset U_i$, the map
\[
 b=\sum_i\lambda_i b_i:E\longrightarrow T^*M_\sigma
\]
is an oriented Lipschitz bundle isomorphism and satisfies $\|\gamma_\sigma b-\gamma\|_{L^\infty}\le\delta$.
\end{lemma}

\begin{proof}
Extend each $\lambda_i b_i$ by zero outside $U_i$.
Their sum is a Lipschitz bundle map, and
\[
 \gamma_\sigma b-\gamma
 =\sum_i\lambda_i(\gamma_\sigma b_i-\gamma)
\]
gives the stated error bound.
On a fixed finite collection of oriented background charts and frames, the matrices of $\gamma$ have uniformly bounded inverses almost everywhere.
Choose $\delta_0$ so that every matrix within $\delta_0$ of $\gamma$ in the prescribed norms has positive determinant and a uniform positive lower bound on its least singular value.
For $\delta<\delta_0$, these conclusions apply to $\gamma_\sigma b$ almost everywhere.
The choice of $\delta_0$ uses only the fixed cotangent structure and background norms.

On a relatively compact common coordinate neighborhood, write $B$ for the locally Lipschitz matrix of $b$ in an oriented Lipschitz frame of $E$ and an oriented smooth cotangent frame of $M_\sigma$.
If $A$ is the matrix expressing the smooth cotangent frame in the original coordinates, then $AB$ represents $\gamma_\sigma b$.
Compatibility and the chosen orientations give a local essential upper bound for $A$ and $\det A>0$ almost everywhere.
Thus $B$ has positive determinant and a positive local lower bound for its least singular value almost everywhere.
Continuity extends this lower bound and the positive determinant to every point.
Matrix inversion is locally Lipschitz on matrices with a positive lower singular-value bound, so $b^{-1}$ is a Lipschitz bundle map.
\end{proof}

\begin{proof}[Proof of Proposition~\ref{prop:degree-one-approximation}]
Fix a Lipschitz inner product on $E$.
In dimension one the oriented metric line bundle has a global positive unit section $s$.
A primitive of $\gamma(s)$ on an oriented coordinate interval is bi-Lipschitz.
On each connected overlap the primitives differ by a constant, so they define a compatible smooth atlas whose coordinate differentials agree.
Sending $s$ to the resulting global one-form gives a bundle isomorphism with zero error.
We now assume $n\ge2$.

\emph{Local coordinates on a finite cover.}
Choose finitely many oriented trivializing charts, each with a Lipschitz orthonormal frame on a neighborhood of a compact set, so that the interiors of these compact sets cover $M$.
Let $g$ be the induced measurable Riemannian metric.
Each coframe is an isometry from $g$ to the Euclidean target almost everywhere.
On fixed relatively compact neighborhoods of the chosen sets, choose $\Lambda\ge1$ with $\Lambda^{-1}|v|\le|v|_g\le\Lambda|v|$ in the original coordinates.
The exterior derivatives of the coframes are uniformly bounded there.
All constants below depend only on this fixed finite collection of trivializations and bounds.

In each chart take Euclidean $r$-balls centered on the grid of mesh $r/\sqrt n$, keeping those that meet the chosen compact set.
For small $r$ these balls form a finite cover in the fixed neighborhoods.
Group them into $N$ families of pairwise disjoint balls, where $N$ is independent of $r$: within each chart take the grid indices modulo an integer greater than $2\sqrt n$ in every coordinate, and use separate families for different charts.
On each ball $U_i$, let $\rho^{(i)}=(\rho^{(i)}_1,\ldots,\rho^{(i)}_n)$ be the image under $\gamma$ of the orthonormal frame chosen on the containing chart, and let $Y_i$ be its radial map centered at the grid point.
Equations \eqref{eq:radial-approximation} and \eqref{eq:radial-recentering} give, for all sufficiently small $r$,
\[
 \|\mathrm dY_i-\rho^{(i)}\|_{L^\infty,g}\le Cr,
 \qquad i(Y_i,q)=1\quad(q\in U_i),
\]
with uniform constants $C,L\ge1$, where $L$ is a BLD bound for the $Y_i$.
The BLD upper bound makes $Y_i$ Lipschitz on the convex ball $U_i$, and degree one makes it a local homeomorphism.
Lifting straight segments in a sufficiently small convex target ball shows that its inverse branches are $L$-Lipschitz in the original coordinates.
The locally bi-Lipschitz restrictions of the $Y_i$ provide the initial coordinate maps.

\emph{Extending the atlas.}
Set
\[
 a_1=C,\qquad a_{k+1}=8a_k+9C+5\quad(1\le k<N),
\]
and take $r$ small enough that $L\Lambda a_Nr<1/2$.
The sequence is increasing and independent of $r$.
We inductively construct a compatible oriented smooth atlas on the union $O$ of the first $k$ families, using local restrictions of maps $Z_h$ satisfying
\[
 \|\mathrm dZ_h-\rho^{(h)}\|_{L^\infty,g}\le a_kr.
\]
For the first family take $Z_h=Y_h$.
Its balls are disjoint, and restrictions of the same map have identity transitions.

For a new ball $U_i$, put $V=U_i\cap O$.
Near $x_0\in V$, choose a restriction of an old map $Z_h$ with convex coordinate image and write $f=Y_i\circ Z_h^{-1}$ on this image.
The coframes satisfy $\rho^{(i)}=R_{ih}\rho^{(h)}$ for a Lipschitz map $R_{ih}$ into $\mathrm{SO}(n)$.
Since $a_kr<1/2$, the differential of $Z_h$ and its inverse have norm at most two between $g$ and the Euclidean metric almost everywhere.
At $x=Z_h^{-1}(y)$, the chain rule gives
\[
 \mathrm d_yf-R_{ih}(x)
 =\big[(\mathrm dY_i-\rho^{(i)})-R_{ih}(x)(\mathrm dZ_h-\rho^{(h)})\big]
    (\mathrm dZ_h)^{-1}.
\]
The right side has norm at most $2(C+a_k)r$.
Shrink the patch until $\|R_{ih}(x)-R_{ih}(x_0)\|<r$.
Lemma~\ref{lem:relative-smooth-approximation} now applies on $U_i$ with
\[
 \eta=[2(C+a_k)+1]r,\qquad \delta=r.
\]
It gives a correction $u=0$ on $U_i\setminus V$ such that $Z_i=Y_i+u$ is smooth in the existing atlas on $V$ and
\[
 \|\mathrm du\|_{L^\infty,g}\le[8(C+a_k)+5]r,
 \qquad \operatorname{Lip}(u)\le\Lambda a_{k+1}r.
\]
Lemma~\ref{lem:adjoining-local-coordinates} adjoins the local restrictions of $Z_i$ to the atlas, since $L\operatorname{Lip}(u)<1/2$.
Moreover,
\[
 \|\mathrm dZ_i-\rho^{(i)}\|_{L^\infty,g}
 \le Cr+[8(C+a_k)+5]r=a_{k+1}r.
\]
The old maps remain unchanged and retain this bound because $a_k\le a_{k+1}$.
Balls in the new family are disjoint, so we can add them all at once.
After $N$ families, the resulting atlas defines the compatible smoothing $\sigma$.

\emph{The comparison map.}
Write $s_{i,j}$ for the chosen frame sections on $U_i$, so $\gamma(s_{i,j})=\rho^{(i)}_j$.
Define $b_i:E|_{U_i}\to T^*M_\sigma|_{U_i}$ by $b_i(s_{i,j})=\mathrm dZ_i^j$.
Here $\mathrm dZ_i^j$ is the smooth differential on $M_\sigma$; its image under $\gamma_\sigma$ is the weak differential of $Z_i^j$ in the original Lipschitz charts.
The source frames are Lipschitz in the original atlas, and local bi-Lipschitz compatibility makes each $b_i$ a Lipschitz bundle map.
In these frames and the original coordinates, the matrix of $\gamma_\sigma b_i-\gamma$ is the transpose of the coefficient matrix of $\mathrm dZ_i-\rho^{(i)}$.
The fixed norm comparisons therefore give
\[
 \|\gamma_\sigma b_i-\gamma\|_{L^\infty(U_i)}\le C_*r
\]
in the prescribed background norms, with $C_*$ independent of $r$.
Let $\delta_0$ be the threshold in Lemma~\ref{lem:averaging-cotangent-comparisons}, which is independent of $\sigma$.
Taking $r$ also small enough that $C_*r<\min\{\delta_0,\varepsilon\}$, that lemma gives the required oriented Lipschitz bundle isomorphism $b$.
\end{proof}

\begin{proof}[Proof of Corollary~\ref{cor:smoothing}]
A compatible smoothing $\sigma$ gives a cotangent structure by viewing locally Lipschitz sections of $T^*M_\sigma$ as Whitney flat one-forms in the original Lipschitz charts.
In smooth coordinates $x=(x^1,\ldots,x^n)$ the radial map for the coordinate coframe is $x\mapsto x-x(p)$, of degree one.
The connection making this coordinate coframe parallel verifies Sullivan's additional connection axiom.
For any chosen Lipschitz inner product, the torsion-free metric connection of Lemma~\ref{lem:metric-connection} defines the associated spin Dirac operator.
Theorem~\ref{thm:local} gives essential self-adjointness relative to the boundary near every point, for every local spin structure.

Conversely, if the local spin Dirac operators satisfy the relative domain condition near every point, then $i(E,\gamma,p)=1$ for every $p$ by Theorem~\ref{thm:local}.
Proposition~\ref{prop:degree-one-approximation} yields the smoothing and the bundle isomorphism for each $\varepsilon>0$.
\end{proof}

In their proof of Theorem~1.1, Heinonen and Keith deduce degree one from local $W^{1,2}$ regularity of the coframe by their Theorem~1.4, then construct a compatible smoothing \cite[\S8.3, p.~34]{heinonen-keith}.
For the single Cartan--Whitney presentation in their Theorem~8.1, the Sobolev regularity assumption on the presentation can be replaced by the assumption that the radial maps are local homeomorphisms \cite[Remark~8.2(a)]{heinonen-keith}.
In Sullivan's setting, Proposition~\ref{prop:degree-one-approximation} recovers his approximation theorem with its $L^\infty$ estimate in the fiberwise operator norm \cite[Theorem~2, p.~331, and its proof, p.~336]{sullivan1995}.

\begin{proof}[Proof of Corollary~\ref{cor:approximation-type}]
By Theorem~\ref{thm:local}, the local degree is one everywhere. Corollary~\ref{cor:smoothing} gives a pair $(\sigma,b)$ for every positive error bound.

Fix a Lipschitz inner product on $E$ and let $g$ be the measurable Riemannian metric induced by $\gamma$.
Consider two pairs $(\sigma_j,b_j)$, $j=1,2$, with $\|\gamma_{\sigma_j}b_j-\gamma\|_{L^\infty}<t$.
Transport the inner product by $b_j$ to $T^*M_{\sigma_j}$ and denote the dual Riemannian metric on $TM_{\sigma_j}$ by $k_j$.
We express each $k_j$ in the original Lipschitz charts using the almost-everywhere differential of the identity $M\to M_{\sigma_j}$.
Choose a local orthonormal frame $(s_i)$ of $E$ on one of these charts.
Then $|v|_{k_j}$ and $|v|_g$ are the Euclidean norms of $((\gamma_{\sigma_j}b_j s_i)(v))_i$ and $((\gamma s_i)(v))_i$, respectively, at almost every point.
On a fixed finite cover the coframe matrices for $\gamma$ have uniformly bounded inverses.
The triangle inequality therefore gives
\[
 (1-Ct)|v|_g\le |v|_{k_j}\le(1+Ct)|v|_g
\]
almost everywhere, with $C$ independent of the two pairs.

Each $k_j$ is continuous in its own smooth atlas.
By uniform approximation in smooth charts and a partition of unity, choose a smooth metric $g_j$ such that $(1+t)^{-1}|v|_{k_j}\le |v|_{g_j}\le(1+t)|v|_{k_j}$.
The identity $f:M_{\sigma_1}\to M_{\sigma_2}$ is locally bi-Lipschitz because both smoothings are compatible with the original atlas.
For $Ct<1$, its differential and that of its inverse have norm at most $K=(1+t)^2(1+Ct)/(1-Ct)$ almost everywhere with respect to $g_1,g_2$.

To pass to lengths, fix $\lambda>1$. About any $x$ and $f(x)$ choose smooth coordinates in which the Riemannian and Euclidean tangent norms differ by a factor of at most $\lambda$. On a smaller convex source coordinate ball mapped into the target chart, the Euclidean weak derivative of $f$ has norm at most $\lambda^2 K$. The $W^{1,\infty}$ estimate on this ball gives the same Lipschitz bound for $f$ in these coordinates. Thus $f$ increases the Riemannian length of any rectifiable curve in the ball by a factor of at most $\lambda^4K$. Subdivide an arbitrary rectifiable curve into such arcs and let $\lambda\downarrow1$. Taking infima over curves and applying the same argument to $f^{-1}$ gives a bi-Lipschitz bound $K$ for the Riemannian distances on each connected component.

Shikata's theorem gives a threshold depending only on dimension such that a bi-Lipschitz constant sufficiently close to one forces the two compact connected Riemannian manifolds to be diffeomorphic \cite[Part~II, Theorem~1, p.~79]{shikata1966}.
Since $C$ is independent of the two pairs and $K\to1$ as $t\downarrow0$, choose $t=\varepsilon_0$ so that the theorem applies to every pair of smoothings with error below $\varepsilon_0$, on each corresponding connected component.
Hence all smoothings with error below $\varepsilon_0$ have the same diffeomorphism type, which occurs at every smaller positive error bound by Corollary~\ref{cor:smoothing}.
\end{proof}

\subsection{Domains of the global Dirac operator}\label{subsec:global-domains}
\begin{proof}[Proof of Corollary~\ref{cor:global}]
We first identify the global minimal domain without assuming that the local degree is one.
We then use a Lipschitz partition of unity and extension by zero to compare the local and global domains.
The local identity $\operatorname{Dom}D_{\min}(B)=W^{1,2}_0(B;S)$ follows by graph-norm completion in \S\ref{subsec:interior-regularity}.
Choose a finite Lipschitz partition of unity $\chi_j$ with $\operatorname{supp}\chi_j\Subset B_j$, where each coordinate ball $B_j$ has closure in a coordinate neighborhood carrying a Lipschitz spin frame for the fixed global spin structure.
The Sobolev norms of the components of $\chi_j u$ in the chosen local frames give an equivalent norm on $W^{1,2}(M;S)$, since base charts have locally bi-Lipschitz transitions and bundle frames have Lipschitz transitions.
For a Lipschitz spinor $u$, apply \eqref{eq:2.6} to each $\chi_j u$.
In $D_E(\chi_j u)=\chi_j D_Eu+[D_E,\chi_j]u$ the commutator is a bounded multiplier.
Summing these estimates and using the bounded coefficients in \eqref{eq:2.4} gives
\begin{equation}\label{eq:global-graph-norm}
 \|u\|_{W^{1,2}(M;S)}
 \asymp \|D_Eu\|_{L^2(M;S)}+\|u\|_{L^2(M;S)} .
\end{equation}
For $u\in W^{1,2}(M;S)$, mollify the components of each $\chi_j u$ in its local spin frame, at scales small enough to keep their supports in $B_j$.
Extend the resulting local sections by zero and sum.
This proves density of Lipschitz spinors in the Sobolev norm, so $\operatorname{Dom}D_{\min}=W^{1,2}(M;S)$ for every cotangent structure under consideration.

We next compare the local and global maximal domains by extension by zero.
Let $w\in\operatorname{Dom}D_{\max}(B)$ have compact support in one of the coordinate balls above, and put $f=D_{\max}(B)w$.
Testing the adjoint identity against compactly supported Lipschitz spinors in $B\setminus\operatorname{supp}w$ shows that $f$ vanishes there.
For any global Lipschitz test spinor $\varphi$, choose a real $\theta\in\operatorname{Lip}_c(B)$ equal to one near $\operatorname{supp}w$.
The zero extensions satisfy
\[
 (\widetilde w,D_E\varphi)_M=(w,D_E(\theta\varphi))_B
 =(f,\theta\varphi)_B=(\widetilde f,\varphi)_M.
\]
Hence $\widetilde w$ belongs to $\operatorname{Dom}D_{\max}$ on $M$.

Suppose now that $D_{\min}$ is self-adjoint.
Then every such extension satisfies $\widetilde w\in\operatorname{Dom}D_{\max}=\operatorname{Dom}D_{\min}=W^{1,2}(M;S)$.
Its compact support implies that $w$ belongs to $W^{1,2}_0(B;S)=\operatorname{Dom}D_{\min}(B)$.
The relative domain condition follows on each $B_j$, so every point has degree one by Theorem~\ref{thm:local}.

Conversely, suppose all local degrees are one.
By Theorem~\ref{thm:local}, we can choose the partition on balls $B_j$ where the relative domain condition holds.
For $u\in\operatorname{Dom}D_{\max}$, the cutoff $\chi_j u$ has compact support in $B_j$, and identity~\eqref{eq:weak-cutoff} shows that $\chi_j u\in\operatorname{Dom}D_{\max}(B_j)$.
Each $\chi_j u$ therefore belongs to the local minimal domain $W^{1,2}_0(B_j;S)$.
Summing gives $\operatorname{Dom}D_{\max}\subset W^{1,2}(M;S)=\operatorname{Dom}D_{\min}$.
The reverse inclusion follows from symmetry, so the two domains agree and $D_{\min}$ is self-adjoint.
The resolvent $(D_{\min}-i)^{-1}$ is bounded into $\operatorname{Dom}D_{\min}$ with its graph norm, and Rellich's theorem on the finite cover makes the inclusion $W^{1,2}(M;S)\hookrightarrow L^2(M;S)$ compact.
Their composition is the resolvent on the Hilbert space and is therefore compact.
Corollary~\ref{cor:smoothing} supplies the compatible smoothing.
\end{proof}

\begin{corollary}\label{cor:domain-defects}
On a sufficiently small ball about each $p$, the points at which the local degree exceeds one form the branch set of the single radial map $F_p$.
Under the hypotheses of Corollary~\ref{cor:global}, if the set $\{q\in M:i(E,\gamma,q)>1\}$ is infinite, then
\[
 \dim_{\mathbb C}\bigl(\operatorname{Dom}D_{\max}/\operatorname{Dom}D_{\min}\bigr)=\infty .
\]
Under the same global hypotheses, if $n\ge3$, a single point at which the local degree exceeds one already implies this conclusion.
\end{corollary}

\begin{proof}
By \eqref{eq:radial-recentering}, the local index of $F_p$ equals the local degree of the cotangent structure at every point of a sufficiently small ball about $p$.
Its branch set consists precisely of the points where this local degree exceeds one.

Suppose $n\ge3$ and, for a contradiction, that $q$ is an isolated branch point on the ball.
Take a connected normal neighborhood $U$ of $q$ for $F_p$ containing no other branch point.
The restriction of $F_p$ to $U$ is proper onto a ball $B$ centered at $F_p(q)$, with $q$ the only point of the fiber over $F_p(q)$ \cite[\S2.9]{martio-vaisala}.
Deleting this fiber gives a proper surjective local homeomorphism
\[
 U\setminus\{q\}\longrightarrow B\setminus\{F_p(q)\},
\]
hence a covering.
Its source is path connected, since removing one point from a connected open subset of $\mathbb R^n$, $n\ge2$, preserves path connectedness.
Since the target is simply connected for $n\ge3$, the covering has one sheet.
Because $q$ is the only point of $U$ over $F_p(q)$, the map $F_p|_U$ is therefore a continuous open bijection and hence a homeomorphism, contrary to $q$ being a branch point.
Thus any nonempty branch set in these dimensions is infinite.

If the set of points at which the local degree exceeds one is infinite, compactness gives a sequence of distinct such points converging to a limit different from every term.
In a chart about the limit, pass to a subsequence whose distances to it decrease by a factor of at least four.
Choose pairwise disjoint coordinate balls $B_j$ about these points, each with a Lipschitz spin frame.
By Theorem~\ref{thm:local}, the relative domain condition fails on each $B_j$.
Choose $w_j$ with compact support in that ball and belonging to $\operatorname{Dom}D_{\max}(B_j)\setminus\operatorname{Dom}D_{\min}(B_j)$.
The zero-extension argument in the proof of Corollary~\ref{cor:global} shows that $\widetilde w_j$ belongs to the global maximal domain.
If a finite sum $\sum_j t_j\widetilde w_j$ belongs to $\operatorname{Dom}D_{\min}$ on $M$, it lies in $W^{1,2}(M;S)$.
Multiplication by a cutoff supported in $B_j$ and equal to one near $\operatorname{supp}w_j$ then gives $t_j w_j\in W^{1,2}_0(B_j;S)=\operatorname{Dom}D_{\min}(B_j)$.
Thus $t_j=0$ for each summand, and the resulting classes are linearly independent in the quotient.
\end{proof}
\section{The spin fundamental class of a compatible smoothing}
\label{sec:spinclass}

We prove Theorem~\ref{thm:index} by comparing the given twisted Dirac operator with a smooth Dirac operator for each sufficiently close approximation $(\sigma,b)$.
Proposition~\ref{prop:degree-one-approximation} supplies such approximations when the local degree is one everywhere.
Lemmas~\ref{lem:twisted-domains}--\ref{lem:twisting-identification} identify the domains and bundles, and Lemma~\ref{lem:weighted-comparison} controls the difference of the operators.
Proposition~\ref{prop:common-domain-path} proves equality of their analytic $K$-homology classes and, in even dimension, their chiral indices.
We then identify the smooth operator's class and apply the smooth index theorem.
Throughout, $C(M)$ acts by multiplication on the $L^2$ spaces and Hilbert modules.

\subsection{Domains and bundle identifications}\label{subsec:spinor-identifications}

\begin{lemma}\label{lem:twisted-domains}
Let $M$ be a closed oriented Lipschitz manifold of dimension $n\ge1$ with a cotangent structure $(E,\gamma)$ in the sense of Heinonen and Keith.
Fix a Lipschitz inner product $h$ and a global spin structure on $E$, with spinor bundle $S$ and induced volume measure $\mu$.
Let $\mathcal V$ be a positive-rank Lipschitz Hermitian vector bundle with a Hermitian connection whose forms in Lipschitz unitary frames have locally essentially bounded coefficients.
The closure of $D_{E,\mathcal V}$ on $\operatorname{Lip}(M;S\otimes\mathcal V)$ in $L^2(M;S\otimes\mathcal V,\mu)$ has domain
\[
 W^{1,2}(M;S\otimes\mathcal V).
\]
If $i(E,\gamma,p)=1$ for every $p\in M$, this is also the maximal domain, and the closure is self-adjoint with compact resolvent.
\end{lemma}

\begin{proof}
In a Lipschitz unitary frame of $\mathcal V$, write the connection as $\mathrm d+A_{\mathcal V}$.
Then
\[
 D_{E,\mathcal V}=D_E\otimes1+\sum_i c_i\otimes A_{\mathcal V}(X_i),
\]
where $A_{\mathcal V}(X_i)$ are locally essentially bounded skew-Hermitian matrices.
On each relatively compact coordinate ball carrying these frames, the sum is a bounded self-adjoint multiplication operator, since each summand has two skew-adjoint factors acting on separate tensor factors.
The graph norms on compactly supported Lipschitz spinors are therefore equivalent, and the adjoints have the same domain and differ by the same bounded term.
Thus the two operators have the same minimal and maximal domains in this trivialization.
Since $\mathcal V$ has positive rank, their relative domain condition is equivalent to that for $D_E$, component by component.

Apply Lemma~\ref{lem:2.2} componentwise, absorbing the twisting term into the $L^2$ bound.
The partition-of-unity and Sobolev approximation argument for~\eqref{eq:global-graph-norm} then identifies the global minimal domain with $W^{1,2}(M;S\otimes\mathcal V)$.
When the local degree is one everywhere, Theorem~\ref{thm:local} gives the relative domain condition on small coordinate balls.
The local domain equalities and the argument in Corollary~\ref{cor:global} identify the global maximal domain with the same space.
The closure is self-adjoint, with compact resolvent by compactness of the Sobolev inclusion.
\end{proof}

With the data of Lemma~\ref{lem:twisted-domains} fixed, assume from now on that $i(E,\gamma,p)=1$ everywhere, and write $D_{E,\mathcal V,\min}$ for the self-adjoint closure of $D_{E,\mathcal V}$.
Fix a compatible smoothing $\sigma$ and an oriented Lipschitz bundle isomorphism $b:E\to T^*M_\sigma$ as in Corollary~\ref{cor:smoothing}.
Write $\gamma_\sigma$ for the inclusion of cotangent sections of $M_\sigma$ into measurable one-forms in the original Lipschitz charts, and set
\begin{equation}\label{eq:spin-approximation}
 \varepsilon=\|\gamma_\sigma b-\gamma\|_{L^\infty}
\end{equation}
in the fixed norms of Corollary~\ref{cor:smoothing}.
The next lemma chooses a smooth metric close to the Lipschitz metric $h_b=(b^{-1})^*h$ and normalizes $b$ to an isometry.

\begin{lemma}\label{lem:spinor-identification}
For each $0<\eta<1/2$, there are a smooth fiber metric $h_\sigma$ on $T^*M_\sigma$ and an orientation-preserving Lipschitz fiberwise isometry
\[
 a:(E,h)\longrightarrow(T^*M_\sigma,h_\sigma)
\]
such that $(1-\eta)h_b\le h_\sigma\le(1+\eta)h_b$ and
\begin{equation}\label{eq:polar-approximation}
 \|\gamma_\sigma a-\gamma\|_{L^\infty}
 \le\varepsilon+C(\|\gamma\|_{L^\infty}+\varepsilon)\eta.
\end{equation}
The constant $C$ depends only on the fixed norm equivalences with $h$ and the coordinate norms on the fixed finite cover.
The map $a$ induces the smooth spin structure transported along $b$ and a Lipschitz fiberwise unitary map $S\to S_\sigma$ to its spinor bundle, compatible with Clifford multiplication.
In even dimension it takes $S^\pm$ onto $S_\sigma^\pm$; in odd dimension both bundles use the irreducible action fixed in \S\ref{sec:1}.
\end{lemma}

\begin{proof}
Approximation in smooth frames and a partition of unity give a smooth metric $h_\sigma$ with $(1-\eta)h_b\le h_\sigma\le(1+\eta)h_b$: compactness supplies a positive lower bound for $h_b$ relative to a smooth background metric.
Define the positive $h$-self-adjoint endomorphism $Q$ by
\[
 h(Qu,v)=h_\sigma(bu,bv).
\]
Then $a=bQ^{-1/2}$ is an orientation-preserving Lipschitz fiberwise isometry.
The spectrum of $Q$ lies in $[1-\eta,1+\eta]$, so
\[
 \|Q^{-1/2}-1\|_{L^\infty,h}\le C\eta
\]
with an absolute constant, where $h$ specifies the fiber operator norm.
Taking the fixed coframe norms in
\[
 \gamma_\sigma a-\gamma
 =(\gamma_\sigma b-\gamma)+\gamma_\sigma b(Q^{-1/2}-1)
\]
and using $\|\gamma_\sigma b\|_{L^\infty}\le\|\gamma\|_{L^\infty}+\varepsilon$ proves~\eqref{eq:polar-approximation}, with the stated dependence on norm equivalences.

The isometry $a$ identifies the oriented orthonormal frame bundles of $E$ and $T^*M_\sigma$.
Compose the given spin covering with this identification, and use metric duality to view cotangent frames as tangent frames.
Give this covering the smooth structure for which its projection onto the smooth orthonormal frame bundle is a local diffeomorphism; the $\operatorname{Spin}(n)$-action is smooth by local lifting.
Since $bQ^{-t/2}$ joins $b$ to $a$ through oriented bundle isomorphisms, this is the spin structure transported along $b$.
On the associated spinor bundles it induces a fiberwise unitary map $S\to S_\sigma$.
The local spin lifts of Lipschitz frames are Lipschitz in smooth trivializations, so this map is Lipschitz.
For an oriented orthonormal frame $(s_i)$ of $E$, it intertwines Clifford multiplication by $s_i$ and $as_i$, preserving chirality in even dimension and the chosen action in odd dimension.
\end{proof}

Fix $h_\sigma$, $a$, and the resulting spinor map.
To identify the twisted Sobolev domains, we also need a smooth bundle isomorphic to $\mathcal V$.

\begin{lemma}\label{lem:twisting-identification}
There are a Lipschitz fiberwise isometric embedding $e:\mathcal V\hookrightarrow M\times\mathbb C^N$, a smooth Hermitian vector bundle $\mathcal V_\sigma$ on $M_\sigma$, and a Lipschitz fiberwise unitary isomorphism $v:\mathcal V\to\mathcal V_\sigma$.
Tensoring $v$ with the spinor map gives a Lipschitz fiberwise unitary bundle map
\[
 I:S\otimes\mathcal V\longrightarrow S_\sigma\otimes\mathcal V_\sigma
\]
over the identity of $M$.
For
\[
 \mathcal W=W^{1,2}(M;S\otimes\mathcal V),\qquad
 \mathcal W_\sigma=W^{1,2}(M_\sigma;S_\sigma\otimes\mathcal V_\sigma),
\]
the induced map $I:\mathcal W\to\mathcal W_\sigma$ is a bounded isomorphism with bounded inverse and intertwines multiplication by Lipschitz functions.
The pullback by $v$ of a smooth Hermitian connection on $\mathcal V_\sigma$ differs from the given connection by an endomorphism-valued one-form with locally essentially bounded coefficients.
\end{lemma}

\begin{proof}
A compatible smooth twisting bundle exists by \cite[Lemma~4.9]{chs}.
For a unitary identification, choose finitely many local unitary frames of $\mathcal V$ and subordinate Lipschitz cutoffs whose squares sum to one.
Their coordinate maps, multiplied by these cutoffs and combined as a direct sum, give the isometric embedding $e$.
The projection $p=ee^*$ is Lipschitz in the smooth charts of $M_\sigma$.
Choose a smooth Hermitian matrix field $\widetilde p$ uniformly close enough to $p$ that its spectrum lies in disjoint neighborhoods of $0$ and $1$ avoiding $1/2$, and define
\[
 p_\sigma=\mathbf1_{(1/2,\infty)}(\widetilde p).
\]
The resolvent contour integral around $1$ shows that $p_\sigma$ is smooth and can be made arbitrarily close to $p$.
Choose the approximation so that $\|p_\sigma-p\|_{L^\infty}<1$.
Then $p_\sigma$ has the same rank as $p$, the map $p_\sigma e$ is a fiberwise isomorphism onto $\operatorname{ran}p_\sigma$, and $e^*p_\sigma e$ is positive and invertible.
The unitary factor in the polar decomposition of $p_\sigma e$ is
\[
 v=(p_\sigma e)(e^*p_\sigma e)^{-1/2}:
 \mathcal V\longrightarrow\mathcal V_\sigma=\operatorname{ran}p_\sigma.
\]
Thus $v$ is a Lipschitz fiberwise unitary isomorphism to the smooth Hermitian bundle $\mathcal V_\sigma$.

Set $I$ to be the tensor product of the spinor map with $v$.
The product rule and the Sobolev chain rule for bi-Lipschitz coordinate changes show that $I$ and its inverse are bounded on the indicated Sobolev spaces.
For the chain rule, localize and approximate by smooth functions; change of variables and the essentially bounded derivatives of the coordinate changes and their inverses allow passage to the Sobolev limit.
Since $I$ covers the identity, it intertwines multiplication by Lipschitz functions.
Smooth connection forms pull back under these coordinate changes to locally essentially bounded forms, and changing frames by $v$ adds its essentially bounded weak derivatives.
Subtracting the given connection forms proves the assertion about their difference.
\end{proof}

Fix the choices in Lemma~\ref{lem:twisting-identification} and a smooth Hermitian connection on $\mathcal V_\sigma$.
Let $D_{\sigma,\mathcal V_\sigma}$ be the corresponding twisted spin Dirac operator for the Riemannian metric dual to $h_\sigma$.

\subsection{Comparison on a common Sobolev domain}\label{subsec:weighted-comparison}

We compare $D_{E,\mathcal V,\min}$ with $D_{\sigma,\mathcal V_\sigma}$ on $\mathcal W$, using a volume weight to preserve symmetry.
Let $\mu_\sigma$ be the volume measure of the smooth metric dual to $h_\sigma$, and write
\[
 \mathcal H=L^2(M;S\otimes\mathcal V,\mu),\qquad
 \mathcal H_\sigma=L^2(M_\sigma;S_\sigma\otimes\mathcal V_\sigma,\mu_\sigma).
\]
The smooth operator $D_{\sigma,\mathcal V_\sigma}$ is self-adjoint with domain $\mathcal W_\sigma$.
The Radon--Nikodym derivative $w=\mathrm d\mu_\sigma/\mathrm d\mu$ and its reciprocal are positive and essentially bounded, so $I:\mathcal H\to\mathcal H_\sigma$ is a bounded isomorphism.
Using the embedding $e$ from Lemma~\ref{lem:twisting-identification}, fix the equivalent Sobolev norm
\[
 \|u\|_{\mathcal W}
 =\|(1\otimes e)u\|_{W^{1,2}(M;S^{\oplus N})},
\]
where the right side uses the Hilbert direct-sum norm from the fixed norm on $W^{1,2}(M;S)$.
Define
\[
 P=wI^{-1}D_{\sigma,\mathcal V_\sigma} I,\qquad \operatorname{Dom}P=\mathcal W\subset\mathcal H.
\]

\begin{lemma}\label{lem:weighted-comparison}
The operator $P$ is symmetric in $\mathcal H$.
For sufficiently small $\|\gamma_\sigma a-\gamma\|_{L^\infty}$, there are constants $C,K>0$ and $C_0,K_0,\delta\ge0$ such that, for every $u\in\mathcal W$,
\begin{equation}\label{eq:weighted-error}
 \|(P-D_{E,\mathcal V,\min})u\|_{\mathcal H}
 \le\delta\|u\|_{\mathcal W}+C_0\|u\|_{\mathcal H},\qquad
 \delta\le C\|\gamma_\sigma a-\gamma\|_{L^\infty},
\end{equation}
and
\[
 \|u\|_{\mathcal W}
 \le K\|D_{E,\mathcal V,\min}u\|_{\mathcal H}+K_0\|u\|_{\mathcal H}.
\]
The smallness bound and $C,K$ depend only on the given cotangent structure, fiber metric, and fixed norms and finite coordinate cover.
The constants $C_0,K_0$ may also depend on the twisting bundle, its connection, and the chosen smooth approximation and bundle identifications.
\end{lemma}

\begin{proof}
For $u,z\in\mathcal W$, the change of measure and fiberwise unitarity of $I$ give
\[
 (u,Pz)_{\mathcal H}=(Iu,D_{\sigma,\mathcal V_\sigma} Iz)_{\mathcal H_\sigma},
\]
so $P$ is symmetric.

Choose a local oriented Lipschitz orthonormal frame $(s_i)$ of $E$.
Write $H,H_\sigma$ for the coefficient matrices of $(\gamma s_i)$ and $(\gamma_\sigma a s_i)$ in the same original oriented Lipschitz chart.
Their coefficients are essentially bounded, their determinants are positive almost everywhere, and $w=(\det H_\sigma)/(\det H)$.
In the corresponding spin frames, the coefficient of $(c_i\otimes1)\partial_\ell$ in $D_{E,\mathcal V,\min}$ and $P$ is the $(\ell,i)$-entry of
\[
 H^{-1}=(\det H)^{-1}\operatorname{adj}H,\qquad
 wH_\sigma^{-1}=(\det H)^{-1}\operatorname{adj}H_\sigma,
\]
respectively.
The common denominator is bounded away from zero, and the adjugate, being polynomial in the entries, is Lipschitz on a fixed bounded set of matrices.
For sufficiently close coframes, the principal coefficient difference on the fixed cover is therefore bounded by $C\|\gamma_\sigma a-\gamma\|_{L^\infty}$.

The zeroth-order coefficients are bounded for each fixed choice of the auxiliary data.
The original connection forms satisfy the bounds in \S\ref{subsec:spin-connection} and the hypothesis on $\mathcal V$; smooth connection forms remain bounded under bi-Lipschitz coordinate changes and Lipschitz frame changes.
The embedding $1\otimes e$ is fiberwise isometric, and the principal coefficients act componentwise on $S^{\oplus N}$.
Derivatives of $e$ and of the cutoffs, together with connection differences, contribute only to $C_0$.
Summing the local estimates gives~\eqref{eq:weighted-error}, with $C$ independent of the twisting bundle and its connection.

The principal parts cancel in $D_E^{\oplus N}(1\otimes e)u-(1\otimes e)D_{E,\mathcal V,\min}u$, leaving a bounded multiplication operator applied to $u$.
Apply~\eqref{eq:global-graph-norm} componentwise and take the Hilbert direct-sum norm.
The isometry $1\otimes e$ gives the claimed graph estimate with $K$ equal to the coefficient of the Dirac norm in the untwisted estimate.
Derivatives of $e$ and the twisting connection terms contribute~to~$K_0$.
\end{proof}

Combining these estimates makes the relative $D_{E,\mathcal V,\min}$-bound of $P-D_{E,\mathcal V,\min}$ small for close coframes.
We use this bound to join $D_{E,\mathcal V,\min}$ to $P$ before removing the volume weight.

\subsection{Homotopy to the smooth Dirac operator}\label{subsec:kasparov-homotopies}

To compare with $D_{\sigma,\mathcal V_\sigma}$ on $\mathcal H_\sigma$, correct the bundle identification for the change of measure.
The unitary $I_w=w^{-1/2}I:\mathcal H\to\mathcal H_\sigma$ satisfies
\[
 I_w\mathcal W=w^{-1/2}\mathcal W_\sigma,\qquad
 I_wPI_w^{-1}=w^{1/2}D_{\sigma,\mathcal V_\sigma} w^{1/2}
 \quad\text{on }I_w\mathcal W.
\]

\begin{proposition}\label{prop:common-domain-path}
There is $\varepsilon_0>0$, depending only on the given cotangent structure, fiber metric, and fixed norms and finite coordinate cover, such that the following holds.
For every pair $(\sigma,b)$ as in Corollary~\ref{cor:smoothing} with $\|\gamma_\sigma b-\gamma\|_{L^\infty}<\varepsilon_0$ and every twisting bundle and connection as in Lemma~\ref{lem:twisted-domains}, the auxiliary choices in Lemmas~\ref{lem:spinor-identification} and~\ref{lem:twisting-identification} can be made so that the families
\[
 \begin{aligned}
 D_t&=(1-t)D_{E,\mathcal V,\min}+tP,&\operatorname{Dom}D_t&=\mathcal W,\\
 T_s&=B_sD_{\sigma,\mathcal V_\sigma} B_s,&\operatorname{Dom}T_s&=B_s^{-1}\mathcal W_\sigma,
 \end{aligned}
 \qquad B_s=((1-s)w+s)^{1/2},
\]
for $t,s\in[0,1]$, define unbounded Kasparov homotopies from $D_{E,\mathcal V,\min}$ to $P$ and from $I_wPI_w^{-1}$ to $D_{\sigma,\mathcal V_\sigma}$, respectively.
Consequently,
\[
 [D_{E,\mathcal V,\min}]=[D_{\sigma,\mathcal V_\sigma}]\quad\text{in }KK_{n\bmod2}(C(M),\mathbb C).
\]
In even dimension the chiral operators $D_{E,\mathcal V,\min}^{+}$ and $D_{\sigma,\mathcal V_\sigma}^+$ are Fredholm with the same index.
\end{proposition}

\begin{proof}
Choose $\varepsilon_0$ within the comparison neighborhood of Lemma~\ref{lem:weighted-comparison}, with $KC\varepsilon_0<1/2$.
For a fixed pair $(\sigma,b)$ with error $\varepsilon<\varepsilon_0$, choose $0<\eta<1/2$ in Lemma~\ref{lem:spinor-identification} so that~\eqref{eq:polar-approximation} gives $\|\gamma_\sigma a-\gamma\|_{L^\infty}<\varepsilon_0$.
Fix this metric, the bundle identifications, and a smooth Hermitian connection on $\mathcal V_\sigma$.
Lemma~\ref{lem:weighted-comparison}, with $R=P-D_{E,\mathcal V,\min}$, gives
\[
 \|Ru\|_{\mathcal H}\le\alpha\|D_{E,\mathcal V,\min}u\|_{\mathcal H}+\beta\|u\|_{\mathcal H},
 \qquad \alpha=K\delta<1,\quad\beta=C_0+\delta K_0,
 \quad u\in\mathcal W.
\]
Both $D_{E,\mathcal V,\min}$ and $P$ are symmetric on $\mathcal W$, so each $D_t$ is symmetric there.
Choose $\tau>0$ with $\alpha+\beta/\tau<1$.
For both signs the spectral theorem gives
\[
 \|tR(D_{E,\mathcal V,\min}\pm i\tau)^{-1}\|_{\mathcal B(\mathcal H)}
 \le\alpha+\beta/\tau<1,\qquad
 D_t\pm i\tau=\bigl(1+tR(D_{E,\mathcal V,\min}\pm i\tau)^{-1}\bigr)(D_{E,\mathcal V,\min}\pm i\tau).
\]
The Neumann series makes the first factor invertible; hence both shifted operators are surjective and $D_t$ is self-adjoint on $\mathcal W$.
The relative bound also implies
\[
 (1-\alpha)\|D_{E,\mathcal V,\min}u\|_{\mathcal H}-\beta\|u\|_{\mathcal H}
 \le\|D_tu\|_{\mathcal H}
 \le(1+\alpha)\|D_{E,\mathcal V,\min}u\|_{\mathcal H}+\beta\|u\|_{\mathcal H}.
\]
By Lemma~\ref{lem:weighted-comparison} and boundedness of $D_{E,\mathcal V,\min}:\mathcal W\to\mathcal H$, these graph norms are equivalent to the $\mathcal W$ norm, uniformly in $t$ for the fixed auxiliary choices.
Compactness of $\mathcal W\hookrightarrow\mathcal H$ gives compact resolvents.
The affine path is norm-continuous in $\mathcal B(\mathcal W,\mathcal H)$, so the isomorphisms $D_t\pm i:\mathcal W\to\mathcal H$ have inverses continuous in $\mathcal B(\mathcal H,\mathcal W)$.

Choose a countably generated complex $*$-subalgebra $\mathcal A\subseteq\operatorname{Lip}(M)$ dense in $C(M)$.
The Hilbert $C([0,1])$-modules $C([0,1],\mathcal H)$ and $C([0,1],\mathcal H_\sigma)$ are countably generated.
A norm-continuous family of compact operators induces a compact module operator: a partition of unity combines local finite-rank approximations into a uniform approximation by finite-rank module operators.
We also use the criterion that a densely defined symmetric module operator is self-adjoint and regular when both shifts by $\pm i$ are surjective \cite[\S3, before Definition~3.1]{kaad}.

Define the pointwise symmetric operator $(\mathcal D u)(t)=D_tu(t)$ on the dense domain $C([0,1],\mathcal W)\subset C([0,1],\mathcal H)$.
The continuous inverses $(D_t\pm i)^{-1}:\mathcal H\to\mathcal W$ take continuous sections into this domain and invert $\mathcal D\pm i$.
Thus $\mathcal D$ is self-adjoint and regular, with compact module resolvents.
Every $f\in\mathcal A$ preserves the domain, and $[D_t,f]$ is an affine, norm-continuous family of bounded multiplication operators, obtained from the principal coefficients and $\mathrm df$.

For the second family, $B_s$ and $B_s^{-1}$ are positive, uniformly bounded multipliers that vary continuously in operator norm, because $w,w^{-1}\in L^\infty$.
Their bounded invertibility defines $\operatorname{Dom}T_s=B_s^{-1}\mathcal W_\sigma$ even when $w$ is only measurable in the spatial variable.
The symmetric operator $T_s$ has resolvents
\begin{equation}\label{eq:weighted-resolvents}
 (T_s\pm i)^{-1}
 =B_s^{-1}(D_{\sigma,\mathcal V_\sigma}\pm iB_s^{-2})^{-1}B_s^{-1}.
\end{equation}
Indeed, $D_{\sigma,\mathcal V_\sigma}\pm iB_s^{-2}$ is closed on $\mathcal W_\sigma$ with adjoint $D_{\sigma,\mathcal V_\sigma}\mp iB_s^{-2}$.
For $z\in\mathcal W_\sigma$, the absolute value of its imaginary part gives
\[
 \|(D_{\sigma,\mathcal V_\sigma}\pm iB_s^{-2})z\|_{\mathcal H_\sigma}\|z\|_{\mathcal H_\sigma}
 \ge(z,B_s^{-2}z)_{\mathcal H_\sigma}
 \ge c\|z\|_{\mathcal H_\sigma}^2,
 \qquad c=\bigl(\sup_s\|B_s\|_{\mathcal B(\mathcal H_\sigma)}\bigr)^{-2}>0.
\]
The bound gives closed range, and its application to the adjoint gives trivial adjoint kernel and hence dense range.
Thus $D_{\sigma,\mathcal V_\sigma}\pm iB_s^{-2}:\mathcal W_\sigma\to\mathcal H_\sigma$ are isomorphisms, with inverses continuous in $\mathcal B(\mathcal H_\sigma,\mathcal W_\sigma)$.
The factorization $T_s\pm i=B_s(D_{\sigma,\mathcal V_\sigma}\pm iB_s^{-2})B_s$ proves~\eqref{eq:weighted-resolvents} and self-adjointness of $T_s$.
The compact inclusion $\mathcal W_\sigma\hookrightarrow\mathcal H_\sigma$ makes these resolvents compact.

On $C([0,1],\mathcal H_\sigma)$ let the symmetric operator $\mathcal T_w$ act pointwise by $T_s$, with domain
\[
 \bigl\{u\in C([0,1],\mathcal H_\sigma):
 s\mapsto B_su(s)\ \text{belongs to }C([0,1],\mathcal W_\sigma)\bigr\}.
\]
This is the dense image of $C([0,1],\mathcal W_\sigma)$ under the bounded invertible multiplier $s\mapsto B_s^{-1}$.
Formula~\eqref{eq:weighted-resolvents} shows that both $(T_s\pm i)^{-1}:\mathcal H_\sigma\to\mathcal H_\sigma$ and $B_s(T_s\pm i)^{-1}:\mathcal H_\sigma\to\mathcal W_\sigma$ vary continuously in norm.
The pointwise resolvents therefore invert $\mathcal T_w\pm i$ on continuous sections, so the same criterion gives self-adjointness and regularity, and the compact-family argument gives compact module resolvents.
Compatibility of the smoothing makes each $f\in\mathcal A$ a Lipschitz multiplier on $\mathcal W_\sigma$.
It commutes with $B_s$ and preserves the stated domain, with
\[
 [T_s,f]=B_s[D_{\sigma,\mathcal V_\sigma},f]B_s
\]
a norm-continuous family of bounded multiplication operators.

These checks give unbounded Kasparov homotopies for $\mathcal A$ \cite[Definitions~3.1 and~4.5]{kaad}.
In even dimension both homotopies are odd for chirality.
In odd dimension they are ungraded; for the graded convention in \S\ref{sec:1}, tensor the modules with $\mathrm{Cl}_1$ and the operators with left multiplication by $\mathbf e$.
Their bounded transforms give Kasparov homotopies by Baaj--Julg \cite{baaj-julg}, \cite[Theorem~3.3]{kaad}.
Evaluation at a parameter value intertwines the resolvents and hence the $C_0(\mathbb R)$ functional calculi.
Applying this to the function $x\mapsto x/((x+i)\sqrt{1+x^2})$ identifies the evaluated bounded transform on the dense range of the corresponding resolvent, and therefore everywhere.
The endpoints and the $C(M)$-linear unitary $I_w$ now give
\[
 [D_{E,\mathcal V,\min}]=[P]=[I_wPI_w^{-1}]=[D_{\sigma,\mathcal V_\sigma}].
\]

In even dimension, self-adjointness and compact resolvent give $D_t$ a finite-dimensional kernel and closed range, with $D_t^-=(D_t^+)^*$ on the chiral domains.
Thus $D_t^+:\mathcal W^+\to\mathcal H^-$ is a norm-continuous Fredholm path and has constant index.
At $t=1$, restricting $I$ to the chiral subspaces gives
\[
 P^+=(wI_-^{-1})D_{\sigma,\mathcal V_\sigma}^+I_+,\qquad
 I_+:\mathcal W^+\xrightarrow{\ \cong\ }\mathcal W_\sigma^+,\qquad
 wI_-^{-1}:\mathcal H_\sigma^-\xrightarrow{\ \cong\ }\mathcal H^-.
\]
The two bounded isomorphisms preserve the index, proving $\operatorname{ind}D_{E,\mathcal V,\min}^{+}=\operatorname{ind}D_{\sigma,\mathcal V_\sigma}^+$.
\end{proof}

\begin{proof}[Proof of Theorem~\ref{thm:index}]
For any sufficiently close pair $(\sigma,b)$, Proposition~\ref{prop:common-domain-path} gives $[D_{E,\mathcal V,\min}]=[D_{\sigma,\mathcal V_\sigma}]$.
For the trivial line bundle with flat connection, $D_{\sigma,\mathcal V_\sigma}$ represents the spin fundamental class of $M_\sigma$ with the spin structure transported along $b$.
With $b$ fixed, a smooth path between two auxiliary metrics gives concordant induced $\operatorname{Spin}^c$ structures and hence the same class \cite[Definition~4.6 and Theorem~4.10]{baum-higson-schick}.
For general $\mathcal V$, the smooth twisted operator represents the analytic class of the geometric cycle $(M_\sigma,\mathcal V_\sigma,\operatorname{id}_M)$ \cite[Theorem~6.1]{baum-higson-schick}.
Since $v$ identifies $[\mathcal V_\sigma]$ with $[\mathcal V]\in K^0(M)$, this is the required twisted fundamental class.

In even dimension, Proposition~\ref{prop:common-domain-path} gives $\operatorname{ind}D_{E,\mathcal V,\min}^{+}=\operatorname{ind}D_{\sigma,\mathcal V_\sigma}^+$.
Since $\operatorname{ch}(\mathcal V_\sigma)=\operatorname{ch}(\mathcal V)$, the Atiyah--Singer theorem gives~\eqref{eq:1.1} \cite[(2.12) and \S5]{atiyah-singer}, \cite[Ch.~III, Theorem~13.10, (13.26)]{lawson-michelsohn}.
\end{proof}

For smooth spin manifolds, Bandara, McIntosh and Ros\'en prove a Riesz-continuity estimate, controlling bounded transforms in operator norm, for metric perturbations under bounds on the reference geometry and on the first derivative of the comparison metric \cite[Theorem~3.1]{bandara-mcintosh-rosen}.
The coframe estimate~\eqref{eq:weighted-error} and the resolvent formula~\eqref{eq:weighted-resolvents} give the two homotopies above for coframes that may have discontinuous coefficients in the original Lipschitz charts.

\begin{corollary}\label{cor:characteristic-number-obstruction}
Let $M$ be a closed oriented Lipschitz manifold of even dimension $n\ge2$, and let $(E,\gamma)$ be a cotangent structure in the sense of Heinonen and Keith.
Fix a Lipschitz inner product and a global spin structure on $E$, and write $S$ for the corresponding spinor bundle and $\mu$ for the induced volume measure.
Let $\mathcal{V}$ be a positive-rank Lipschitz Hermitian vector bundle with a Hermitian connection whose connection forms in Lipschitz unitary frames have locally essentially bounded coefficients.
Write $[M]\in H_n(M;\mathbb Z)$ for the oriented homology fundamental class.
If
\[
 \big\langle\widehat A(E)\operatorname{ch}(\mathcal{V}),[M]\big\rangle\notin\mathbb Z,
\]
then $i(E,\gamma,p)>1$ for some $p\in M$.
Consequently, $D_E$ with initial domain $\operatorname{Lip}(M;S)$ is not essentially self-adjoint in $L^2(M;S,\mu)$.
\end{corollary}

\begin{proof}
Suppose that $i(E,\gamma,p)=1$ for every $p\in M$.
Proposition~\ref{prop:degree-one-approximation} gives a compatible smoothing $\sigma$ and an oriented Lipschitz bundle isomorphism $b:E\to T^*M_\sigma$ with approximation error sufficiently small for Theorem~\ref{thm:index}.
The map $b$ and a smooth metric identify $E$ with $T^*M_\sigma$ and $TM_\sigma$, so $\widehat A(E)=\widehat A(TM_\sigma)$.
Theorem~\ref{thm:index} therefore gives
\[
 \big\langle\widehat A(E)\operatorname{ch}(\mathcal{V}),[M]\big\rangle
 =\operatorname{ind}D_{E,\mathcal{V},\min}^{+}\in\mathbb Z,
\]
contrary to the hypothesis.
Since the local degrees are positive integers, there is a point $p$ with $i(E,\gamma,p)>1$.
By Corollary~\ref{cor:global}, a point of local degree greater than one prevents essential self-adjointness of $D_E$ on $\operatorname{Lip}(M;S)$.
\end{proof}

Sullivan's eight-dimensional example motivates this obstruction \cite[p.~332]{sullivan1995}.

\section{A torus metric not isometric to any smooth Riemannian metric}
\label{sec:exactmetric}

To prove Theorem~\ref{thm:exactmetric}, we construct a torus metric whose Gaussian curvature has no continuous extension across the circle where the metric fails to be smooth.
The regularity theorem for isometries then rules out an identity $g=\Phi^*g'$ almost everywhere for a smooth metric $g'$ and a bi-Lipschitz homeomorphism $\Phi$.
For a bi-Lipschitz map $\Phi$, the pullback $\Phi^*g'$ is defined using the almost-everywhere differential of $\Phi$.
Commutators with multiplication by Lipschitz functions recover the metric and give the corresponding obstruction for the spin Dirac operator.

\subsection{The torus metric and its Dirac operator}\label{subsec:torus-dirac}

Equip $M=\mathbb R^2/\mathbb Z^2$ with its usual orientation and global coframe $(\mathrm dx,\mathrm dy)$.
Take $E=T^*M$ with the standard inclusion $\gamma$ of its Lipschitz sections into measurable one-forms.
Fix the spin structure induced by the standard global tangent frame $(\partial_x,\partial_y)$.
Choose a nonnegative smooth cutoff $\eta$ supported in $(-1/4,1/4)$ and equal to one near zero.
On $(-1/2,1/2)$ set $a(x)=2+\eta(x)(\max\{x,0\})^2$ and extend $a$ periodically.
The function $a$ equals $2$ near $-1/2$ and $1/2$, so its periodic extension is smooth at the identified endpoints.
It is smooth away from $x=0\bmod1$.
Near zero, $a'(x)=2\max\{x,0\}$ is Lipschitz, so $a$ is $C^{1,1}$.
Choose the fiber inner product on $E$ for which $\rho_1=\mathrm dx$ and $\rho_2=a\,\mathrm dy$ are orthonormal.
Its matrix in the coordinate coframe is $\operatorname{diag}(1,a^{-2})$.
The dual metric on $TM$ and its volume measure are
\[
 g=\mathrm dx^2+a^2\,\mathrm dy^2,\qquad \mathrm d\mu=a\,\mathrm dx\,\mathrm dy .
\]
The fiber inner product on $E$ and the tangent metric $g$ are $C^{1,1}$, since $a$ is $C^{1,1}$ and $a\ge2$.
The positive rescaling from $(\partial_x,\partial_y)$ to $(\partial_x,a^{-1}\partial_y)$ determines the same spin structure.
Metric duality identifies the latter frame with $(\rho_1,\rho_2)$ in $E$ and gives the corresponding spin structure on $E$.
Write $S$ for its spinor bundle.
The Cartan equations \eqref{eq:2.2} give $\omega_{21}=-\omega_{12}=a'\,\mathrm dy$.
In the spin frame lifting the orthonormal frame $(\rho_1,\rho_2)$ of $E$, formula~\eqref{eq:2.4} gives the spin connection form
\[
 A=\frac{a'}2\,\mathrm dy\,c_1c_2 .
\]
Since $X_1=\partial_x$, $X_2=a^{-1}\partial_y$, and $c_2c_1c_2=c_1$, the Dirac operator is
\[
 D_E=c_1\left(\partial_x+\frac{a'}{2a}\right)+a^{-1}c_2\partial_y .
\]

\begin{lemma}\label{lem:torus-dirac-self-adjoint}
For the metric $g$ and spin structure constructed above, $D_E$ with initial domain $\operatorname{Lip}(M;S)$ is essentially self-adjoint in $L^2(M;S,\mu)$.
Its closure has domain $W^{1,2}(M;S)$.
\end{lemma}

\begin{proof}
In the coordinate coframe $(\mathrm dx,\mathrm dy)$, the radial map based at $p$ is translation by $-p$ in a local lift to $\mathbb R^2$.
Its local degree at $p$ is one.
The change to $(\rho_1,\rho_2)$ is the Lipschitz map $\operatorname{diag}(1,a)$ into $\mathrm{GL}^+(2,\mathbb R)$, so Lemma~\ref{lem:radial-degree} gives local degree one for the orthonormal coframe as well.
Theorem~\ref{thm:local} therefore gives the relative domain condition near every point.
Corollary~\ref{cor:global} shows that the closure is self-adjoint with domain $W^{1,2}(M;S)$.
\end{proof}

Essential self-adjointness also follows from Bandara and Saratchandran's theorem for complete Lipschitz metrics on smooth spin manifolds \cite[Theorem~1.1]{bandara-saratchandran}.
Indeed, $g$ is uniformly equivalent to the flat metric and hence complete.
The correspondence between the flat orthonormal frame and $(\partial_x,a^{-1}\partial_y)$ identifies the flat spinor bundle with $S$.
It sends smooth sections of the flat spinor bundle, represented by smooth periodic $\Sigma_2$-valued functions, to Lipschitz sections of $S$.
On this transported domain, the spin Dirac operator in that theorem has the displayed expression for $D_E$, so this restriction of $D_E$ is essentially self-adjoint.
Every symmetric extension of an essentially self-adjoint operator lies between that operator and its self-adjoint closure, and therefore has the same closure.
Applying this fact to $D_E$ on $\operatorname{Lip}(M;S)$ proves essential self-adjointness on the initial domain used here.
We write $D$ for the self-adjoint closure of $D_E$.

\subsection{The obstruction from Gaussian curvature}\label{subsec:curvature-obstruction}

\begin{proposition}\label{prop:torus-metric-obstruction}
For the metric $g$ constructed in \S\ref{subsec:torus-dirac}, there are no smooth Riemannian surface $(M',g')$ and bi-Lipschitz homeomorphism $\Phi:M\to M'$ such that $g=\Phi^*g'$ almost everywhere.
\end{proposition}

\begin{proof}
Suppose such a homeomorphism $\Phi$ exists.
Since $M'$ is homeomorphic to the torus, it is a compact surface.
Restrict $\Phi$ to a coordinate neighborhood whose image lies in a target chart, taking the image itself as the target domain.
The restriction is a bi-Lipschitz bijection between coordinate domains with locally $C^{1,1}$ metrics and satisfies the metric pullback identity almost everywhere.
The regularity theorem for Riemannian isometries in Matveev and Troyanov \cite[Theorem~2.2, $(2)\Rightarrow(3)$]{matveev-troyanov}, applied with $k=1$ and $\alpha=1$, shows that the map $\Phi$ is locally a $C^{2,1}$ diffeomorphism and $\Phi^*g'=g$ everywhere.
The source metric $g$ is smooth on $M\setminus\{x=0\bmod1\}$, and the target metric $g'$ is smooth on $M'$.
The same regularity theorem, applied on this complement for arbitrarily large $k$, shows that $\Phi$ is a smooth local isometry on $M\setminus\{x=0\bmod1\}$.

On $M\setminus\{x=0\bmod1\}$, the curvature form and Gaussian curvature satisfy
\[
 K_g\,\rho_1\wedge\rho_2=\mathrm d\omega_{12}=-a''\,\mathrm dx\wedge\mathrm dy,
 \qquad K_g=-a''/a .
\]
Fix a point $(0,y_0)$ on the circle and choose a local lift of a neighborhood to $\mathbb R^2$ on which $\eta=1$.
For $x<0$ sufficiently close to zero, $a(x)=2$ and $K_g(x,y_0)=0$.
For $x>0$ sufficiently close to zero, $a(x)=2+x^2$ and $K_g(x,y_0)=-2/(2+x^2)$.
The local isometry gives $K_g(x,y_0)=K_{g'}(\Phi(x,y_0))$ for all sufficiently small nonzero $x$.
Since $g'$ is smooth and $\Phi$ is continuous, the function $x\mapsto K_{g'}(\Phi(x,y_0))$ is continuous at zero, so
\[
 \begin{aligned}
 K_{g'}(\Phi(0,y_0))
   &=\lim_{x\to0^-}K_g(x,y_0)=0,\\
 K_{g'}(\Phi(0,y_0))
   &=\lim_{x\to0^+}K_g(x,y_0)=-1,
 \end{aligned}
\]
a contradiction.
\end{proof}

\subsection{Recovering the metric from Dirac commutators}\label{subsec:dirac-metric-recovery}

To deduce the operator assertion of Theorem~\ref{thm:exactmetric} from Proposition~\ref{prop:torus-metric-obstruction}, we show that the intertwining identities in the theorem force $g=\Phi^*g'$ almost everywhere.

\begin{proposition}\label{prop:dirac-intertwiner-metric}
Let $D$ be the self-adjoint closure in Lemma~\ref{lem:torus-dirac-self-adjoint}.
Let $\Phi:M\to M'$ be a bi-Lipschitz homeomorphism onto a smooth Riemannian spin surface $(M',g')$ with spinor bundle $S'$.
Write $D'$ for the self-adjoint closure of its spin Dirac operator.
Suppose a unitary $\mathcal{U}_\Phi:L^2(M';S')\to L^2(M;S)$ satisfies
\[
 \mathcal{U}_\Phi(\operatorname{Dom}D')=\operatorname{Dom}D,\qquad
 D\mathcal{U}_\Phi=\mathcal{U}_\Phi D'
 \quad\text{on }\operatorname{Dom}D',
\]
and
\[
 \mathcal{U}_\Phi(fv)=(f\circ\Phi)\mathcal{U}_\Phi v
\]
for $f\in C(M')$ and $v\in L^2(M';S')$.
Here the $L^2$ spaces use the respective Riemannian volume measures.
Then $g=\Phi^*g'$ almost everywhere.
\end{proposition}

\begin{proof}
We first establish the commutator formula on the domain of the closed operator.
For a real Lipschitz function $h$ on $M$, the endomorphism field $\sum_i c_iX_ih$ is essentially bounded.
Since $D$ is the closure of $D_E$ on Lipschitz spinors, for every $u\in\operatorname{Dom}D$ there are Lipschitz spinors $u_j$ such that $u_j\to u$ and $D_Eu_j\to Du$ in $L^2(M;S,\mu)$.
Then $hu_j\to hu$ in $L^2(M;S,\mu)$, and the product rule for \eqref{eq:2.4} gives
\[
 \begin{aligned}
 D_E(hu_j)
   &=hD_Eu_j+\sum_i c_i(X_ih)u_j\\
   &\longrightarrow hDu+\sum_i c_i(X_ih)u
     \quad\text{in }L^2(M;S,\mu).
 \end{aligned}
\]
Closedness of $D$ yields $hu\in\operatorname{Dom}D$ and $[D,h]u=\sum_i c_i(X_ih)u$.
Thus $[D,h]$ extends to a bounded multiplication operator on $L^2(M;S,\mu)$, which we continue to denote by $[D,h]$.
Squaring this bounded extension and using the Clifford relations gives
\begin{equation}\label{eq:commutator-metric}
 [D,h]=\sum_i c_i X_i h,\qquad [D,h]^2=-|\mathrm dh|_{g^{-1}}^2\operatorname{Id}_S .
\end{equation}

We next use the intertwining identities to compare cotangent norms.
Take a smooth real function $f$ on $M'$.
The manifold $M'$ is compact because it is homeomorphic to $M$, so $f$ is Lipschitz.
Since $\Phi$ is bi-Lipschitz, $h=f\circ\Phi$ is Lipschitz as well, and \eqref{eq:commutator-metric} applies to $h$.
The domain equality, Dirac intertwining identity, and compatibility with multiplication give
\[
 [D,f\circ\Phi]=\mathcal U_\Phi[D',f]\mathcal U_\Phi^{-1}
\]
first on $\operatorname{Dom}D$ and then on all of $L^2(M;S,\mu)$ by boundedness.
The same Clifford calculation for $D'$ shows that $[D',f]^2$ is multiplication by the smooth function $-|\mathrm df|_{(g')^{-1}}^2$.
Square the commutator identity and apply the multiplication identity for $\mathcal U_\Phi$ to this function.
The resulting scalar multiplication operators are equal on $L^2(M;S,\mu)$, so their multipliers agree almost everywhere:
\[
 |\mathrm d(f\circ\Phi)|_{g^{-1}}^2=|\mathrm df|_{(g')^{-1}}^2\circ\Phi
 \quad\text{almost everywhere}.
\]

We recover the metric from finitely many coordinate functions so that all required identities hold outside one null set.
Choose finitely many coordinate neighborhoods $U_\alpha$ and open subsets $V_\alpha\Subset U_\alpha$ covering $M'$.
For each $\alpha$, multiply the coordinate functions on $U_\alpha$ by a smooth cutoff supported in $U_\alpha$ and equal to one near $\overline V_\alpha$, and extend the products by zero to $M'$.
These global smooth functions agree with the coordinate functions on $V_\alpha$.
Apply the equality of squared norms of differentials to these finitely many functions and to their pairwise sums within each chart.
Outside the union of the resulting exceptional null sets, polarization gives the corresponding equalities of inner products of differentials.
Also discard the null set where $\Phi$ is not differentiable.
For any remaining point $x$, choose $\alpha$ with $\Phi(x)\in V_\alpha$.
The chosen functions agree with the target coordinates near $\Phi(x)$, so in local source coordinates the chain rule expresses these inner-product equalities as
\[
 D\Phi_x\,g_x^{-1}\,D\Phi_x^T=(g'_{\Phi(x)})^{-1}.
\]
Taking difference quotients in the lower bi-Lipschitz bound gives $|D\Phi_xv|\ge c|v|$ in local coordinate norms for some $c>0$, so $D\Phi_x$ is invertible wherever it exists.
Inverting the displayed matrix identity yields
\[
 g_x=D\Phi_x^Tg'_{\Phi(x)}D\Phi_x
 \quad\text{almost everywhere}.
\]
Thus $g=\Phi^*g'$ almost everywhere.
\end{proof}

\begin{proof}[Proof of Theorem~\ref{thm:exactmetric}]
The construction in \S\ref{subsec:torus-dirac} gives a $C^{1,1}$ metric on the standard torus with the prescribed spin structure, and Lemma~\ref{lem:torus-dirac-self-adjoint} proves essential self-adjointness on Lipschitz spinors.
Any smooth manifold homeomorphic to $M$ is a compact surface.
Proposition~\ref{prop:torus-metric-obstruction} excludes a bi-Lipschitz pullback of a smooth Riemannian metric.
A unitary satisfying the conditions of the theorem would give such a pullback by Proposition~\ref{prop:dirac-intertwiner-metric}, a contradiction.
\end{proof}

In Theorem~\ref{thm:exactmetric}, the cotangent structure $(E,\gamma)$ is already induced by the standard smooth structure on the torus.
The prescribed metric $g$ cannot equal $\Phi^*g'$ almost everywhere for a bi-Lipschitz homeomorphism $\Phi$ and a smooth Riemannian metric $g'$.
For a real Lipschitz function $h$, formula~\eqref{eq:commutator-metric} determines $|\mathrm dh|_{g^{-1}}^2$ almost everywhere as the scalar multiplier in $-[D,h]^2$.
Together with the Dirac intertwining identity, compatibility with multiplication by continuous functions transports this formula for $h=f\circ\Phi$, with $f$ smooth, and forces the metric pullback identity.
An abstract unitary equivalence of unbounded operators need not intertwine multiplication by continuous functions.
\bibliographystyle{alpha}
\bibliography{sullivan_lipschitz}
\enlargethispage{\baselineskip}
\end{document}